\pdfoutput=1
\documentclass[11pt]{article}

\usepackage[letterpaper,margin=1.25in]{geometry}
\usepackage{amssymb}
\usepackage{amsmath}
\usepackage{amsthm}
\usepackage{amsfonts}
\usepackage{bm}
\usepackage{graphicx}
\usepackage{xcolor}
\usepackage{url}
\usepackage{tikz}
\usetikzlibrary{arrows.meta,decorations.pathreplacing}

\definecolor{varA}{HTML}{3B2F9E}  
\definecolor{varB}{HTML}{2A7DE1}  
\definecolor{varC}{HTML}{F06B3C}  

\definecolor{blk1}{HTML}{0F9D8A}
\definecolor{blk2}{HTML}{E69F00}
\definecolor{blk3}{HTML}{C2569B}
\definecolor{blk4}{HTML}{5B7FD6}
\definecolor{blk5}{HTML}{B5651D}
\def\tintone{100}\def\tinttwo{66}\def\tintthree{40}\def\tintfour{20}

\definecolor{inkmuted}{HTML}{6B6B6B}
\definecolor{gridgray}{HTML}{BDBDBD}

\tikzset{
  blockrule/.style={draw=gridgray, line width=0.5pt},
  frame/.style={draw=black!70, line width=0.6pt},
  opthick/.style={-{Stealth[length=2.6mm]}, line width=1pt},
  note/.style={font=\footnotesize, text=inkmuted},
  lbl/.style={font=\small},
  brace/.style={decorate, decoration={brace, amplitude=3pt}, line width=0.5pt},
}

\usepackage{booktabs}
\usepackage{array}
\usepackage[numbers,square,comma]{natbib}
\usepackage{authblk}
\usepackage{algorithm}
\usepackage[noend]{algpseudocode}
\usepackage{hyperref}
\hypersetup{
  colorlinks=true,
  linkcolor=blue!55!black,
  citecolor=blue!55!black,
  urlcolor=blue!55!black,
  pdftitle={Block Column Subset Selection: Understanding Greedy Volume Pivoting},
  pdfauthor={Jamie Haddock, Riley Murray, Mitchell T. Scott}}
\usepackage{placeins}

\newtheorem{theorem}{Theorem}[section]
\newtheorem{corollary}[theorem]{Corollary}
\newtheorem{proposition}[theorem]{Proposition}
\newtheorem{lemma}[theorem]{Lemma}
\newtheorem{example}[theorem]{Example}
\newtheorem{definition}[theorem]{Definition}
\theoremstyle{remark}
\newtheorem{remark}{Remark}[section]

\def\mydefb#1{\expandafter\def\csname bf#1\endcsname{\mathbf{#1}}}
\def\mydefallb#1{\ifx#1\mydefallb\else\mydefb#1\expandafter\mydefallb\fi}
\mydefallb aAbBcCdDeEfFgGhHiIjJkKlLmMnNoOpPqQrRsStTuUvVwWxXyYzZ\mydefallb

\def\mydefb#1{\expandafter\def\csname cal#1\endcsname{\mathcal{#1}}}
\def\mydefallb#1{\ifx#1\mydefallb\else\mydefb#1\expandafter\mydefallb\fi}
\mydefallb aAbBcCdDeEfFgGhHiIjJkKlLmMnNoOpPqQrRsStTuUvVwWxXyYzZ\mydefallb

\def\mydefb#1{\expandafter\def\csname bb#1\endcsname{\mathbb{#1}}}
\def\mydefallb#1{\ifx#1\mydefallb\else\mydefb#1\expandafter\mydefallb\fi}
\mydefallb CEGHIKNPQRSTVZ\mydefallb

\def\mydefgreek#1{\expandafter\def\csname bf#1\endcsname{\text{\boldmath$\mathbf{\csname #1\endcsname}$}}}
\def\mydefallgreek#1{\ifx\mydefallgreek#1\else\mydefgreek{#1}%
	\lowercase{\mydefgreek{#1}}\expandafter\mydefallgreek\fi}
\mydefallgreek {alpha}{Alpha}{beta}{Beta}{gamma}{Gamma}{delta}{Delta}{epsilon}{Epsilon}{varepsilon}{Varepsilon}{zeta}{Zeta}{eta}{Eta}{theta}{Theta}{iota}{Iota}{kappa}{Kappa}{lambda}{Lambda}{mu}{Mu}{nu}{Nu}{omicron}{Omicron}{pi}{Pi}{rho}{Rho}{sigma}{Sigma}{tau}{Tau}{upsilon}{Upsilon}{varphi}{phi}{Phi}{xi}{Xi}{chi}{Chi}{psi}{Psi}{omega}{Omega}\mydefallgreek

\DeclareMathOperator*{\argmax}{argmax}

\DeclareMathOperator{\range}{range}
\DeclareMathOperator{\vol}{\mathbb{V}ol}
\DeclareMathOperator{\rank}{rank}

\newcommand{\tensor}[1]{\bm{\mathcal{#1}}}
\newcommand{\starM}{\star_\mathbf{M}}

\newcommand{\volM}{\vol_{\mathbf{M}}}

\def\tA{{\tensor{A}}}
\def\tB{{\tensor{B}}}

\def\tI{{\tensor{I}}}

\def\tP{{\tensor{P}}}
\def\tQ{{\tensor{Q}}}
\def\tR{{\tensor{R}}}
\def\tS{{\tensor{S}}}

\def\tU{{\tensor{U}}}
\def\tV{{\tensor{V}}}

\def\vtheta{{\bm{\theta}}}
\def\va{{\bm{a}}}

\def\ve{{\bm{e}}}

\def\vs{{\bm{s}}}

\def\vu{{\bm{u}}}

\def\vw{{\bm{w}}}
\def\vx{{\bm{x}}}
\def\vy{{\bm{y}}}

\def\mA{{\mathbf{A}}}
\def\mB{{\mathbf{B}}}
\def\mC{{\mathbf{C}}}
\def\mD{{\mathbf{D}}}
\def\mE{{\mathbf{E}}}
\def\mF{{\mathbf{F}}}

\def\mH{{\mathbf{H}}}
\def\mI{{\mathbf{I}}}

\def\mK{{\mathbf{K}}}

\def\mM{{\mathbf{M}}}

\def\mP{{\mathbf{P}}}
\def\mQ{{\mathbf{Q}}}
\def\mR{{\mathbf{R}}}
\def\mS{{\mathbf{S}}}
\def\mT{{\mathbf{T}}}
\def\mU{{\mathbf{U}}}
\def\mV{{\mathbf{V}}}

\def\mX{{\mathbf{X}}}

\def\mZ{{\mathbf{Z}}}
\def\mzero{{\bm{0}}}
\def\mPi{\bm{\Pi}}
\def\mSigma{\bm{\Sigma}}

\def\unfold{{\mathrm{unfold}}}
\def\fold{{\mathrm{fold}}}
\def\stack{{\mathrm{stack}}}

\newcommand{\Vmax}{\overline{V}}
\newcommand{\Vmin}{\underline{V}}

\title{Block Column Subset Selection:\\ Understanding Greedy Volume Pivoting}

\author[1]{Jamie Haddock}
\author[2]{Riley Murray}
\author[3]{Mitchell T. Scott}
\affil[1]{Department of Mathematics, Harvey Mudd College, Claremont, CA, USA\protect\\
  \texttt{jhaddock@g.hmc.edu}}
\affil[2]{Sandia National Laboratories, Livermore, CA, USA\protect\\
  \texttt{rjmurr@sandia.gov}}
\affil[3]{Department of Mathematics, Emory University, Atlanta, GA, USA\protect\\
  \texttt{mitchell.scott@emory.edu}}
\date{\today}

\begin{document}

\maketitle

\begin{abstract}
We study column subset selection when the columns of a matrix come in equal-sized blocks that must be selected whole.
In column-pivoted QR, the norm of a residual column is also its volume.
For a block these quantities can differ, and we study the pivot rule that chooses the residual block of largest volume.
For a matrix augmented with an identity, we bound the worst volume relative to the best and show that this bound is attained.
In this setting greedy pivoting retains at least a fraction $1 - 1/e$ of the optimal log-volume.
A maximum-volume selection can miss the bounds on residual singular values that rank-revealing QR gives for other selections of the same number of blocks.
Equal block widths also let us represent each block as one tubal column of a third-order tensor.
We define a volume through the singular tubes of the $\starM$-product.
This tubal volume bounds block volume from above for every orthogonal transform $\mM$.
For a single residual block, the minimum tubal volume over such transforms is its matrix volume, giving a tensor interpretation of the greedy pivot rule.
We compare pivot rules with demonstrations on weather tower placement and gate set tomography.
\end{abstract}



\section{Introduction}
\subsection{Selecting whole blocks}

We consider the column subset selection problem in which the columns of a matrix come in blocks of equal width and we can select only whole blocks.
A sensor that measures several quantities at one location over time gives such a block, with one column for each quantity and one choice of location for all columns in the block.
Given a budget of blocks, we seek a selection whose columns span a parallelepiped of large volume.
For a matrix with at least as many rows as columns, this volume is the product of its singular values.
The greedy pivot rule projects the remaining blocks onto the orthogonal complement of the columns selected so far and chooses the residual block of largest volume; see Algorithm~\ref{alg:blockqr}.
We call this rule \emph{block greedy}.
Up to transposition, this is the rule of Saito \textit{et al.}\ for vector-sensor placement~\cite{Saito2020vector,Saito2021vector}.
In the setting for this paper, defined in Section \ref{ssec:setup-problem}, the block constraint concerns which columns may be selected together.
We note that this contrasts with blocked implementations of QR with column pivoting (QRCP), where pivots are grouped during the factorization solely to take advantage of matrix--matrix operations~\cite{duersch2017randomized,MOHvdG:2017:QR,BQRRP}.

\subsection{Volume and rank revelation}

For individual columns, Businger--Golub QRCP chooses the residual column of largest Euclidean norm~\cite{businger_linear_1965}.
That norm is the factor by which appending the column multiplies the volume of the current selection.
For $k$ columns the greedy rule attains at least $1/k!$ of the maximum volume; there are matrices for which the fraction it attains decreases exponentially with $k$~\cite{civril_selecting_2009}.
Ipsen and Saibaba use the classical greedy bound for submodular maximization~\cite{Nemhauser1978} to bound the log-volume attained by QRCP in terms of the optimal log-volume and the smallest singular value of the matrix~\cite{ipsen2026revisiting}.
Their bound for QRCP assumes that every singular value is at least one, which naturally holds in Bayesian D-optimal design due to the prior (Lemma~\ref{lem:floor}).

Volume also enters the analysis of rank-revealing factorizations.
In a rank-revealing QR factorization the leading columns capture the large singular values of the matrix, and the singular values of the residual are bounded in terms of the trailing singular values of the matrix~\cite{gu_efficient_1996,damle_how_2024}.
Damle \textit{et al.}\ show how local tests on volume under individual exchanges give such bounds~\cite{damle_how_2024}.
There are complications to extending Damle \textit{et al.}'s methodology to the block setting.
One complication is that when working with whole blocks, the largest residual Frobenius norm and the largest residual volume can identify different pivots.
Which volume and singular value bounds can a selection of whole blocks satisfy?
Bounds attainable by any selection set a target for an efficient pivot rule.

\subsection{Blocks as tensor columns}

For blocks of width $b$, the entries in a given row of one block form a vector of length $b$, called a tube.
Folding each block into a column of tubes arranges the matrix as a third-order tensor; see Figure~\ref{fig:starM-fold}.
The $\star_\mM$-product gives an algebra for these third-order tensors in which a selection of $k$ tubal columns has $k$ singular tubes~\cite{kernfeld2015tensor}.
What do the singular tubes tell us about the volume of the selected blocks?
A pivoted tensor QR factorization also selects whole tubal columns~\cite{hao2013facial}.
How do its pivots depend on the choice of transform $\mM$?

\subsection{Outline and contributions}

Section~\ref{sec:setup} formalizes the block selection problem and the method that we study.

Section~\ref{sec:blockRR} explores guarantees for block selections.
For a matrix augmented with an identity, we bound the worst volume relative to the best at a prescribed block budget and give matrices attaining the bound.
This augmentation arises in Bayesian $D$-optimal design after a change of coordinates normalizes the prior precision to the identity.
Building on work of Ipsen and Saibaba~\cite{ipsen2026revisiting}, the classical submodular guarantee~\cite{Nemhauser1978} gives block greedy at least a fraction $1 - 1/e$ of the optimal information gain.
When the smallest singular value of every nonempty group of up to $2k - 1$ blocks is bounded below by a positive constant, greedy retains at least $1 - 1/e$ of the optimal log-volume measured above a floor determined by that constant.
A selection of $k$ blocks of maximum volume can violate the residual singular value bounds that another selection meets at order $k$.

Section~\ref{sec:starM} investigates block volume in the tensor algebra of the $\star_{\mM}$ product.
We define tubal volume through singular tubes and prove that, for every orthogonal transform, it bounds the volume of the selected matrix columns from above.
For a single residual block the minimum over orthogonal transforms equals its matrix volume.
Block greedy therefore scores each candidate by its smallest tubal volume, while the tensor QR pivot rules we compare use a prescribed transform throughout.
It remains open which residual bounds on singular tubes lead to useful strategies for selecting tubal columns.

Section~\ref{sec:demos} presents numerical experiments on synthetic and real data.
In the gate set tomography example we fit a three-qubit model to simulated data from each selection and compare the fitted models on held-out circuits.

\section{Problem and method}\label{sec:setup}

\subsection{Block selection and volume}\label{ssec:setup-problem}
Let $\mA=[\mA_1\ \mA_2\ \cdots\ \mA_n]$ be a real $m\times nb$ matrix whose blocks $\mA_j$ have $b$ columns each.
The blocks are \emph{atomic}: a \emph{selection} is a set $S$ of block indices in $[n]=\{1,\dots,n\}$, and the retained matrix $\mA_S:=[\mA_j]_{j\in S}$ has $|S|b$ columns.
We write $\mPi_S$ for the orthogonal projector onto $\range(\mA_S)$, so that $\mPi_\emptyset=\mzero$.

We write $\sigma_1(\mB)\ge\sigma_2(\mB)\ge\cdots$ for the singular values of a matrix $\mB$, of which there are as many as the smaller dimension of $\mB$.
The \emph{volume} of $\mB$, written $\vol(\mB)$, is the product of these singular values; if $\mB$ has at least as many rows as columns, then $\vol(\mB)^2=\det(\mB^\top\mB)$.
To keep index ranges simple, we also set $\sigma_i(\mB)=0$ when $i$ exceeds the smaller dimension of $\mB$, and we write $\sigma_{\min}(\mB)$ for the singular value of $\mB$ whose index is its number of columns, so that $\sigma_{\min}(\mB)$ is positive exactly when $\mB$ has full column rank.
We write $\|\cdot\|_2$ and $\|\cdot\|_F$ for the spectral and Frobenius norms.

We call $\vol(\mA_S)$ the \emph{block volume} of the selection $S$, with $\vol(\mA_\emptyset)=1$.
Given a budget of $k$ blocks, where $k \leq \min\{ n, m/b\}$, we write $\Vmax_k$ and $\Vmin_k$ for the largest and smallest block volumes of selections of $k$ blocks, so that $\Vmax_0=\Vmin_0=1$.
We seek $k$ blocks of maximum volume and assess an approximate selection by comparing its volume with $\Vmax_k$.

We give priority to the volume because of two roles that it plays.
For single columns, Damle \textit{et al.}\ show that volume is fundamental to the analysis of rank-revealing factorizations~\cite{damle_how_2024}.
In Bayesian experimental design, for the matrix $\mA$ of Section~\ref{ssec:setup-prior}, the logarithm of the block volume is the $D$-optimal criterion.

\subsection{Block greedy}\label{ssec:setup-greedy}
Algorithm~\ref{alg:blockqr} extends Businger--Golub pivoting to blocks.
At each step it moves to the front the block whose residual has the largest volume, where the residual of a block is what remains after projecting out the blocks already selected.
Up to transposition, it is the greedy rule of Saito \textit{et al.}\ for sensors that measure several quantities~\cite{Saito2020vector,Saito2021vector}.

\begin{algorithm}[htb]
\caption{Block greedy}
\label{alg:blockqr}
\begin{algorithmic}[1]
\Require $\mA \in \bbR^{m \times nb}$ with $n$ blocks of $b$ columns, budget $k \le n$ with $kb \le m$
\Ensure Block permutation $\pi$, orthogonal $\mQ$, matrix $\mR$ that is upper triangular in its first $kb$ columns
\State $\pi \gets (1,\dots,n)$
\State $\mQ \gets \mI_m$
\For{$t = 1,\dots,k$}
  \State $r \gets (t-1)b$ \Comment{number of columns already removed}
  \For{$j = t,\dots,n$} \Comment{trailing blocks}
    \State $\mC_j \gets \mA\big(r+1:m,\ (j-1)b+1 : jb\big) \in \bbR^{(m-r)\times b}$
  \EndFor
  \State $p \gets \argmax_{j \in \{t,\dots,n\}} \vol(\mC_j)$ \Comment{greedy step}
  \State Swap blocks $t$ and $p$ in $\mA$; swap $\pi_t \leftrightarrow \pi_p$
  \State $[\,\mQ_t,\ \sim\,] \gets \mathrm{qr}(\mC_p)$, with $\mQ_t \in \bbR^{(m-r)\times (m-r)}$
  \State $\mA(r+1:m,\ :) \gets \mQ_t^\top \mA(r+1:m,\ :)$ \Comment{apply to lower portion of $\mA$}
  \State $\mQ \gets \mQ\,\mathrm{diag}(\mI_r,\ \mQ_t)$
\EndFor
\State \Return $\pi,\ \mQ,\ \mR = \mA$
\end{algorithmic}
\end{algorithm}

The score $\vol(\mC_j)$ in the greedy step is the volume of the residual of the block in position $j$.
To see this, consider step $t$ of the algorithm, let $S=\{\pi_1,\dots,\pi_{t-1}\}$ be the set of blocks already selected, and suppose that $\mA_S$ has full column rank.
Let $\mZ$ be the last $m-r$ columns of the current $\mQ$, where $r=(t-1)b$; its columns are an orthonormal basis for the orthogonal complement of $\range(\mA_S)$.
The trailing block $\mC_j$ is then $\mZ^\top\mA_{\pi_j}$, where $\mA_{\pi_j}$ is the block of the original matrix that is now in position $j$.
Hence $\mC_j^\top\mC_j=\mA_{\pi_j}^\top(\mI-\mPi_S)\mA_{\pi_j}$, and the score of the block in position $j$ is
\begin{equation}\label{eq:greedy-score}
\vol(\mC_j)=\vol\bigl((\mI-\mPi_S)\mA_{\pi_j}\bigr).
\end{equation}
If $\mA_S$ is rank deficient, then the largest score at an earlier step was zero, and from that step on both sides of~\eqref{eq:greedy-score} are zero for every trailing block.

For every selection $S$ with $(|S|+1)b\le m$ and every block $i$ outside $S$, the Schur-complement formula for the determinant of $\mA_{S\cup\{i\}}^{\top}\mA_{S\cup\{i\}}$~\cite{horn_matrix_2013} gives
\begin{equation}\label{eq:vol-chain}
\vol(\mA_{S\cup\{i\}})=\vol(\mA_S)\,\vol\bigl((\mI-\mPi_S)\mA_i\bigr),
\end{equation}
where both sides vanish if $\mA_S$ does not have full column rank.
By~\eqref{eq:greedy-score}, the score of a block is therefore the factor by which it would multiply the volume of the blocks already selected, and each step of block greedy multiplies that volume by the largest available factor.

For $b=1$ the residual $\mC_j$ is a single column and its volume is its Euclidean norm, so block greedy is QR with Businger--Golub pivoting~\cite{businger_linear_1965}, up to how ties are broken.
For $b>1$ the Frobenius norm and the volume of a residual block are different scores.
Pivoting on $\|\mC_j\|_F$ gives a rule that we call \emph{block-Frobenius QRCP}; like block greedy, it is Businger--Golub pivoting when $b=1$.
Section~\ref{sec:demos} compares the volumes that the two rules attain.

\subsection{Selection with a prior}\label{ssec:setup-prior}
In Bayesian optimal experimental design, the block selection problem arises with a matrix of a particular form.
Consider a linear model with $m_0$ parameters $\vtheta$ and $nb$ candidate observations $\vy = \mX^{\top}\vtheta+\bm{\eta}$, where $\mX$ is a real $m_0\times nb$ matrix.
The prior is $\vtheta\sim\mathcal N(0,\mI_{m_0})$, and the noise is $\bm{\eta}\sim\mathcal N(0,\alpha^{-2}\mI_{nb})$ for a positive $\alpha$.
The observations come in $n$ groups of $b$, such as the measurements of one candidate sensor, and a group must be acquired whole or not at all; block $j$ of $\mX$ holds group $j$.
A general Gaussian prior, and noise that is uncorrelated between groups, reduce to this form by a change of variables that keeps the groups together.

We stack $\alpha\mX$ on an identity matrix and set
\[
\mA=\begin{bmatrix}\alpha\mX\\ \mI_{nb}\end{bmatrix},
\qquad
\mA_j=\begin{bmatrix}\alpha\mX_j\\ \mE_j\end{bmatrix},
\]
where $\mE_j$ is block $j$ of $\mI_{nb}$.
This $\mA$ has $m=m_0+nb$ rows, and in running text we write it as $[\alpha\mX;\mI]$.
Since $\mA_S^{\top}\mA_S=\mI+\alpha^2\mX_S^{\top}\mX_S$, Sylvester's determinant identity gives
\begin{equation}\label{eqn:EIG}
\log\vol(\mA_S)=\tfrac12\log\det\bigl(\mI_{m_0}+\alpha^2\mX_S\mX_S^{\top}\bigr),
\end{equation}
the Bayesian $D$-optimality criterion: it is the expected information gain of the observations in $S$, in units of nats~\cite{CV95}.
The term $\mI_{m_0}$ in \eqref{eqn:EIG} is the prior precision.
Algebraically, it is there because of the identity block in $\mA$.

We therefore say that this $\mA$ \emph{carries a prior}, and we call $\log\vol(\mA_S)$ the \emph{information gain} of the selection $S$.
\emph{Block $D$-optimal design} chooses $k$ groups of observations to maximize the information gain, so it is the problem of Section~\ref{ssec:setup-problem} for this $\mA$.
For single columns this is the known link between $D$-optimal design and column subset selection~\cite{eswar_bayesian_2025, chen2026optimalsensorplacementgaussian}.
Every $\mA_S$ has full column rank, because $\mA_S^{\top}\mA_S\succeq\mI$, so by~\eqref{eq:greedy-score} and~\eqref{eq:vol-chain} block greedy is the greedy algorithm for block $D$-optimal design.

\section{Guarantees for block selections}\label{sec:blockRR}

This section asks what can be guaranteed about the block volume of a selection of $k$ blocks: for every selection when $\mA$ carries a prior (Section~\ref{ssec:bound}), for the selection that block greedy returns (Section~\ref{ssec:greedy}), and for selections that satisfy bounds on singular values (Section~\ref{ssec:block-singular-values}).

\subsection{Best case and worst case}\label{ssec:bound}

Throughout this subsection $\mA=[\alpha\mX;\mI]$ carries a prior, as in Section~\ref{ssec:setup-prior}.
The worst volume $\Vmin_k$ is the baseline against which a selection rule can be measured, so we ask how small $\Vmin_k/\Vmax_k$ can be.

All of the answers are bounds of the form
\begin{equation}\label{eq:template}
\vol(\mA_S)\ \ge\ \omega_{k,n,b}\;g(\mX,\alpha)\;\Vmax_k,
\end{equation}
which hold for a class of selections $S$, with a constant $\omega_{k,n,b}>0$ and a function $g$ of the data.
They are expressed through
\begin{equation}\label{eq:Phi}
\Phi_p(\mB):=\prod_{i=1}^{p}\bigl(1+\sigma_i(\mB)^2\bigr)^{1/2}
\end{equation}
and the two integers
\begin{equation}\label{eq:qr}
q:=\min(k,n-k),
\qquad
d:=\min\{bq,\ \rank\mX\}.
\end{equation}
We also write $\Lambda:=\sigma_1(\mA)=(1+\|\alpha\mX\|_2^2)^{1/2}$. The 1 in each factor of $\Phi_p$ and in $\Lambda$ comes from the identity block of $\bfA$, that is, from the prior.

Two facts about a matrix that carries a prior are needed.

\begin{lemma}[Prior floor; monotonicity]\label{lem:floor}
Let $U,W\subseteq[n]$ be disjoint.
Every singular value of $(\mI-\mPi_U)\mA_W$ is at least $1$, and
\begin{equation}\label{eq:bth}
\vol(\mA_{U\cup W})=\vol(\mA_U)\,\vol\bigl((\mI-\mPi_U)\mA_W\bigr)
\ \ge\ \vol(\mA_U).
\end{equation}
In particular $\vol(\mA_W)\ge1$ for every $W$, and $\Vmax_\ell$ is nondecreasing in $\ell$.
\end{lemma}

\begin{proof}
Let $\mP_W$ be the orthogonal projector onto the coordinates of the identity rows that belong to the blocks in $W$.
Every $\mA_i$ with $i\notin W$ vanishes on these coordinates, so $\mP_W\mA_U=\mzero$ and hence $\mP_W\mPi_U=\mzero$.
For every $\vx$, $\|(\mI-\mPi_U)\mA_W\vx\|\ge\|\mP_W(\mI-\mPi_U)\mA_W\vx\| =\|\mP_W\mA_W\vx\|=\|\vx\|$.
The identity in \eqref{eq:bth} is the Schur-complement formula for $\det(\mA_{U\cup W}^{\top}\mA_{U\cup W})$ \cite{horn_matrix_2013}, and the inequality follows from the first claim.
For monotonicity, extend an optimal $\ell$-set by further blocks.
\end{proof}

\begin{lemma}[Three upper bounds]\label{lem:upper}
Let $U,W\subseteq[n]$ be disjoint.
Then
\begin{enumerate}
\item[\emph{(i)}] $\vol\bigl((\mI-\mPi_U)\mA_W\bigr)\le\vol(\mA_W)$;
\item[\emph{(ii)}] $\vol(\mA_W)\le\prod_{j\in W}\vol(\mA_j)$;
\item[\emph{(iii)}] $\vol(\mA_W)=\Phi_{|W|b}(\alpha\mX_W) \le\Phi_{\min\{|W|b,\,\rank\mX\}}(\alpha\mX)$.
\end{enumerate}
\end{lemma}

\begin{proof}
(i) $\sigma_i(\mP\mB)\le\|\mP\|_2\,\sigma_i(\mB)$, and $\|\mI-\mPi_U\|_2\le1$.
(ii) This is Fischer's inequality for the positive definite matrix $\mA_W^{\top}\mA_W$, whose diagonal blocks are $\mA_j^{\top}\mA_j$ \cite{horn_matrix_2013}.
(iii) From $\mA_W^{\top}\mA_W=\mI+\alpha^2\mX_W^{\top}\mX_W$ we get $\vol(\mA_W)^2=\prod_{i\le|W|b}\bigl(1+\sigma_i(\alpha\mX_W)^2\bigr)$.
Since $\mX_W$ is a column submatrix of $\mX$, interlacing gives $\sigma_i(\mX_W)\le\sigma_i(\mX)$, and $\sigma_i(\mX_W)=0$ for $i>\min\{|W|b,\rank\mX\}$.
\end{proof}

\begin{theorem}[Worst case versus optimum]\label{thm:bound}
For all $S,T\subseteq[n]$ with $|S|=|T|=k$,
\begin{equation}\label{eq:key}
\vol(\mA_S)\ \le\ \vol(\mA_T)\,\vol(\mA_{S\setminus T}),
\qquad
|S\setminus T|\le q=\min(k,n-k).
\end{equation}
Consequently, writing $v_{[1]}\ge v_{[2]}\ge\cdots\ge v_{[n]}$ for the single-block volumes $\vol(\mA_j)$ in decreasing order,
\begin{align}
\Vmin_k&\ \ge\ \Vmax_k\big/\Vmax_q, \label{eq:inst}\\
\Vmin_k&\ \ge\ \Vmax_k\Big/\textstyle\prod_{j=1}^{q}v_{[j]}, \label{eq:fischer}\\
\Vmin_k&\ \ge\ \Vmax_k\big/\Phi_d(\alpha\mX)\ \ge\ \Lambda^{-d}\,\Vmax_k, \label{eq:spectral}
\end{align}
and \eqref{eq:inst} implies \eqref{eq:fischer} and \eqref{eq:spectral}.
\end{theorem}

\begin{proof}
Lemma~\ref{lem:floor} with $(U,W)=(S,T\setminus S)$, then with $(U,W)=(T,S\setminus T)$, and Lemma~\ref{lem:upper}(i) give
\begin{align*}
\vol(\mA_S)\ \le\ \vol(\mA_{S\cup T})
&=\vol(\mA_T)\,\vol\bigl((\mI-\mPi_T)\mA_{S\setminus T}\bigr)\\
&\le\ \vol(\mA_T)\,\vol(\mA_{S\setminus T}).
\end{align*}
The set $S\setminus T$ lies in both $S$ and $[n]\setminus T$, so $|S\setminus T|\le q$.
Take $S$ optimal and $T$ worst.
By Lemma~\ref{lem:floor}, $\vol(\mA_{S\setminus T})\le\Vmax_{|S\setminus T|}\le\Vmax_q$, which is \eqref{eq:inst}.
For every $U$ with $|U|=q$, Lemma~\ref{lem:upper}(ii) and $\vol(\mA_j)\ge1$ give $\vol(\mA_U)\le\prod_{j\le q}v_{[j]}$, and Lemma~\ref{lem:upper}(iii) gives $\vol(\mA_U)\le\Phi_d(\alpha\mX)$; so $\Vmax_q$ is at most both denominators.
Finally, each of the $d$ factors of $\Phi_d(\alpha\mX)$ is at most $\Lambda$.
\end{proof}

In log-volume, the comparison with the union uses monotonicity, and projecting out $T$ bounds the gain from adding $S\setminus T$ by its gain from the empty set, an instance of the diminishing returns used in Theorem~\ref{thm:greedy}.

The bound \eqref{eq:inst} says that the worst $k$ blocks fall short of the best $k$ by at most the volume of the best $q$ blocks.
The other two bounds are weaker, but their denominators are easier to evaluate: that of \eqref{eq:fischer} needs only the volumes of single blocks, and that of \eqref{eq:spectral} only the spectrum of $\alpha\mX$.
The next theorem shows that all three can hold with equality.

\begin{theorem}[The bound is attained]\label{thm:summary}
Fix $m_0,n,k,b$ with $1\le k<n$, put $d_\star:=\min\{b\min(k,n-k),\,m_0\}$, and let $L>0$.
Let $\mX_\star\in\bbR^{m_0\times nb}$ have the standard basis vectors $\ve_1,\dots,\ve_{d_\star}$ of $\bbR^{m_0}$ as its first $d_\star$ columns and zeros elsewhere.
For $\mA=[L\mX_\star;\mI]$,
\[
\Vmin_k=1,
\qquad
\Vmax_k=\Vmax_q=\prod_{j=1}^{q}v_{[j]}
=\Phi_{d}(L\mX_\star)=(1+L^2)^{d_\star/2},
\qquad
d=d_\star,
\]
so \eqref{eq:inst}--\eqref{eq:spectral} hold with equality.
Hence
\begin{equation}\label{eq:minimax}
\min_{\mX,\,\alpha\,:\ \|\alpha\mX\|_2\le L}\
\Vmin_k / \Vmax_k
=(1+L^2)^{-\min\{b\min(k,n-k),\,m_0\}/2}.
\end{equation}
\end{theorem}

\begin{proof}
The nonzero columns of $\mX_\star$ lie in the first $\ell:=\lceil d_\star/b\rceil\le q$ blocks, and the other $n-\ell\ge k$ blocks are zero.
If $T$ consists of $k$ zero blocks, then $\mA_T$ has orthonormal columns and $\vol(\mA_T)=1$, so $\Vmin_k=1$ by Lemma~\ref{lem:floor}.
If $S\supseteq\{1,\dots,\ell\}$, which is possible because $\ell\le q\le k$, then $L\mX_{\star,S}$ has exactly $d_\star$ nonzero singular values, all equal to $L$, so $\vol(\mA_S)=(1+L^2)^{d_\star/2}=\Phi_{d_\star}(L\mX_\star)$, and by Lemma~\ref{lem:upper}(iii) no selection does better; the same holds for $\Vmax_q$.
Let $c_j$ be the number of nonzero columns in block $j$; these numbers vanish for $j>\ell$ and sum to $d_\star$.
The single-block volumes are $(1+L^2)^{c_j/2}$.
Finally $\rank\mX_\star=d_\star$ and $\|L\mX_\star\|_2=L$.
For \eqref{eq:minimax}, every admissible $(\mX,\alpha)$ has $\Lambda\le(1+L^2)^{1/2}$ and $d\le d_\star$, so \eqref{eq:spectral} gives the lower bound, and $(\mX_\star,L)$ attains it.
\end{proof}

For every selection, then, the template~\eqref{eq:template} holds with $\omega_{k,n,b}=1$ and $g=\Phi_d(\alpha\mX)^{-1}$ or $g=\Lambda^{-d}$, and by Theorem~\ref{thm:summary} neither the constant nor the exponent $d$ can be improved in the worst case over matrices with $\|\alpha\mX\|_2\le L$.

When $n\ge2k$ the bounds \eqref{eq:inst}--\eqref{eq:spectral} amount to the statement that the information gain of every selection is nonnegative, $\Vmin_k\ge1$.
This cannot be improved for every selection, because the matrix of Theorem~\ref{thm:summary}, which contains blocks that carry no information, has $\Vmin_k=1$.
Anything stronger has to come from the selection rule or from an assumption on the data.

\subsection{What block greedy guarantees}\label{ssec:greedy}

Block greedy is not always close to the best selection.
The next example is a trap for it.

\begin{example}[The $6\times6$ family]\label{ex:sixbysix}
Fix $\varepsilon\in(0,1)$, $\delta>0$, and take $b=2$, $k=2$, $n=3$ and $\mA=\mX$, without a prior, where
\[
\mX=\begin{pmatrix}
1&0&\sqrt{1-\varepsilon^2}&0&0&0\\
0&0&\varepsilon&1&0&0\\
0&1&0&0&\sqrt{1-\varepsilon^2}&0\\
0&0&0&0&\varepsilon&1\\
\delta&0&0&0&0&0\\
0&\delta&0&0&0&0
\end{pmatrix},
\]
with blocks $\mX_1,\mX_2,\mX_3$.
Then $\vol(\mX_1)=1+\delta^2>\vol(\mX_2)=\vol(\mX_3)=\sqrt{1-\varepsilon^2}$, so block greedy takes block~1 first.
But $\range(\mX_1)$ is within $O(\delta)$ of $\operatorname{span}\{\ve_1,\ve_3\}\subset\range(\mX_2)\oplus\range(\mX_3)$, so block~1 ``poisons'' the first column of each of the other two blocks.
One computes $\vol(\mX_G)=\delta\sqrt{1-\varepsilon^2}\sqrt{1+\delta^2}$ for the greedy selection $G=\{1,2\}$ (or $\{1,3\}$) and $\vol(\mX_{S^\star})=1-\varepsilon^2$ at $S^\star=\{2,3\}$, which is the best selection when $\delta\sqrt{1+\delta^2}\le\sqrt{1-\varepsilon^2}$, so
\begin{equation}\label{eq:sixratio}
\frac{\vol(\mX_G)}{\vol(\mX_{S^\star})}
=\frac{\delta\sqrt{1+\delta^2}}{\sqrt{1-\varepsilon^2}}
\ \xrightarrow[\ \delta\to0\ ]{}\ 0 .
\end{equation}
\end{example}

Without a prior, then, block greedy does not secure a fixed fraction of $\Vmax_k$: for no $k,b\ge2$ is there a constant $c_{k,b}>0$ such that the selection $G$ of block greedy satisfies $\vol(\mA_G)\ge c_{k,b}\,\Vmax_k$ for every $\mA$.
To see this for every $k,b\ge2$, pad each block of Example~\ref{ex:sixbysix} with $b-2$ unit columns and add $k-2$ blocks $\beta\mI_b$, with $\beta$ large, all in new coordinates; this keeps the ratio~\eqref{eq:sixratio}.
This is a difference between blocks and single columns: for $b=1$, greedy selection keeps at least a fraction $1/k!$ of the largest volume of $k$ columns~\cite{civril_selecting_2009}.

\begin{figure}[!t]
  \centering
  \includegraphics[width=\textwidth]{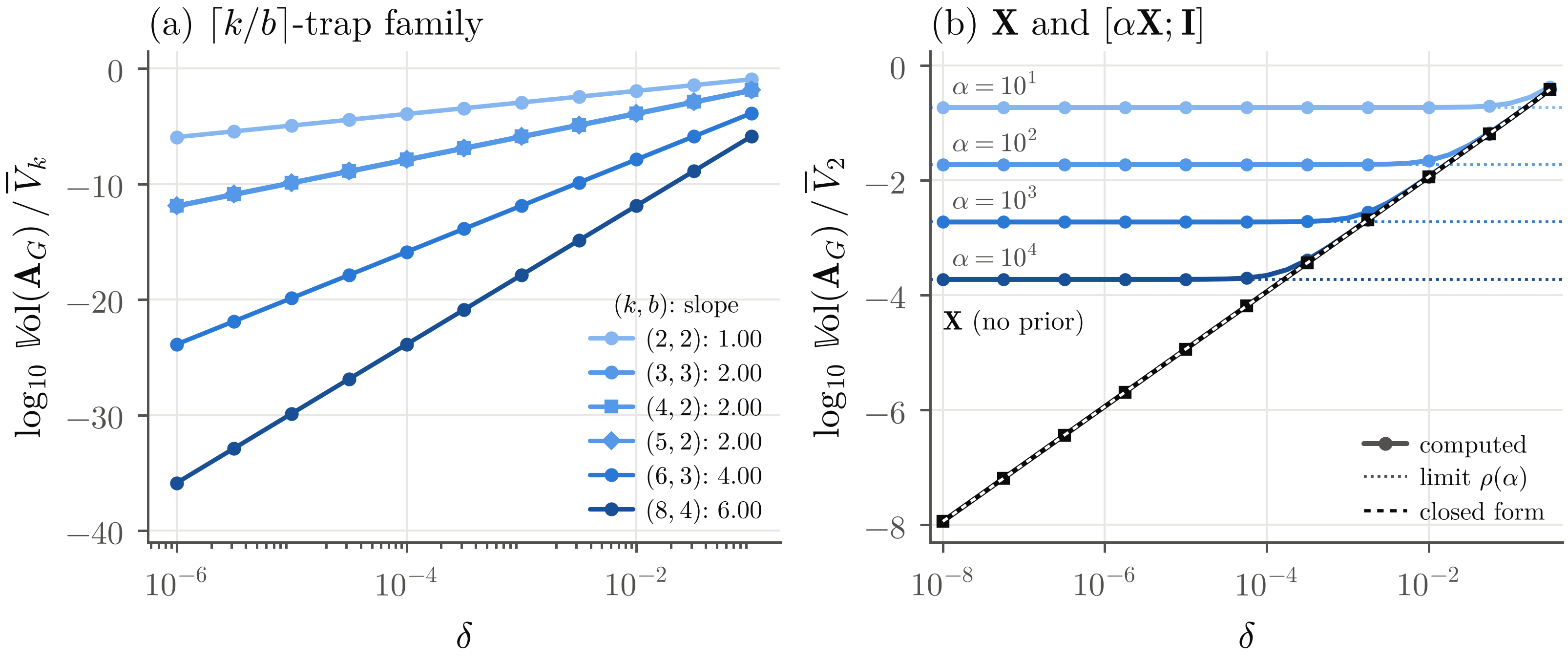}
  \caption{Loss of block greedy on the trap constructions.
  (a)~The $\lceil k/b\rceil$-trap family with $\varepsilon=1/2$, colored by the exponent $k-\lceil k/b\rceil$ (the three families with exponent~2 coincide); legend: $(k,b)$ and the slope fitted over $\delta\le10^{-3}$.
  (b)~Example~\ref{ex:sixbysix} with $\varepsilon=1/2$, without the prior (black) and with it, $\mA=[\alpha\mX;\mI]$ (blue, darker for larger $\alpha$); dotted: the limit $\rho(\alpha)$; white dashes: the closed form.}
  \label{fig:res-sharp}
\end{figure}

Figure~\ref{fig:res-sharp}(a) shows a family, with $\lceil k/b\rceil$ blocks like $\mX_1$ each poisoning $b$ blocks like $\mX_2$, on which the computed ratio of the volume of block greedy to the best volume decays like $\delta^{\,k-\lceil k/b\rceil}$; the construction is in the code that accompanies the paper (Section~\ref{sec:demos}).

Theorem~\ref{thm:greedy} below applies with or without a prior.
Its finite-budget factor is at least $1 - 1/e$, since $(1 - 1/k)^k \le e^{-1}$ for every positive integer $k$.
Without a prior, the theorem measures log-volume above a floor set by the smallest singular values of groups of blocks: in Example~\ref{ex:sixbysix}, $\log\vol(\mX_G)$ tends to $-\infty$ as $\delta\to0$ while $\log\Vmax_2$ stays fixed.

\begin{theorem}[Block greedy keeps a fixed fraction of the log-volume above a floor]
\label{thm:greedy}
Let $\mA$ be any real matrix with $n$ blocks of $b$ columns, with or without a prior, let $1\le k\le n$, and let $\gamma>0$ satisfy $\sigma_{\min}(\mA_U)\ge\gamma$ for every nonempty set $U$ of at most $2k-1$ blocks; for instance $\gamma=\sigma_{\min}(\mA)$ if $\mA$ has full column rank.
Then the selection $G$ of Algorithm~\ref{alg:blockqr} satisfies
\[
\log\frac{\vol(\mA_G)}{\gamma^{kb}}\ \ge\ \bigl(1-(1-1/k)^k\bigr)
\log\frac{\Vmax_k}{\gamma^{kb}}\ \ge\ (1-1/e)\log\frac{\Vmax_k}{\gamma^{kb}} .
\]
\end{theorem}

\begin{proof}
We show that a shifted log-volume is nondecreasing and submodular on small sets of blocks, and then apply the classical greedy argument of Nemhauser, Wolsey and Fisher~\cite{Nemhauser1978}.
For sets of at most $2k-1$ blocks let $F(S):=\log\vol(\mA_S)-|S|\,b\log\gamma$, so that $F(\emptyset)=0$.
By the Schur-complement formula, $F(S\cup\{j\})-F(S)=\log\vol\bigl((\mI-\mPi_S)\mA_j\bigr)-b\log\gamma$, which is the logarithm of the score of block $j$ in Algorithm~\ref{alg:blockqr}, shifted by a constant.
The Gram matrix of $(\mI-\mPi_S)\mA_j$ is the Schur complement of $\mA_S^{\top}\mA_S$ in $\mA_{S\cup\{j\}}^{\top}\mA_{S\cup\{j\}}\succeq\gamma^2\mI$, hence $\succeq\gamma^2\mI$, so the gain is nonnegative; and if $S\subseteq S'$, then $\mA_j^{\top}(\mI-\mPi_{S'})\mA_j\preceq\mA_j^{\top}(\mI-\mPi_S)\mA_j$, so the gain does not increase.
Thus $F$ is nondecreasing and submodular on sets of at most $2k-1$ blocks.
Let $G_t$ consist of the first $t$ greedy picks and let $S^\star$ be an optimal set of $k$ blocks.
At each step $t < k$, the greedy argument compares the next gain with the gains from adding the blocks of $S^\star \setminus G_t$ to $G_t$ one at a time.
These additions take $G_t$ to $G_t \cup S^\star$, a set of at most $t + k \le 2k - 1$ blocks.
The argument therefore gives $F(G) \ge (1 - (1 - 1/k)^k)\,F(S^\star)$.
The last inequality holds because $\Vmax_k\ge\gamma^{kb}$.
\end{proof}

When $\mA$ carries a prior, every singular value of every $\mA_U$ is at least $1$ (Lemma~\ref{lem:floor}), so $\gamma=1$ is admissible and Theorem~\ref{thm:greedy} gives $\log\vol(\mA_G)\ge(1-(1-1/k)^k)\log\Vmax_k$: block greedy keeps at least a fraction $1-1/e$ of the optimal information gain.
This is the classical guarantee of Nemhauser, Wolsey and Fisher for greedy maximization of a monotone submodular function~\cite{Nemhauser1978}, which also underlies greedy sensor selection~\cite{5717225}; guarantees for batch greedy experimental design are given in~\cite{JMLR:v22:20-1023}.

For single columns, bounds of this kind are due to Ipsen and Saibaba: with a prior, Lemma~\ref{lem:floor} supplies the hypothesis $\sigma_{\min}\ge1$ of their bound for Businger--Golub pivoting~\cite[Thm.~4.1]{ipsen2026revisiting}, and without one, Theorem~\ref{thm:greedy} with $b=1$ and $\gamma=\sigma_{\min}(\mA)$ is their scaled bound~\cite[Cor.~4.2]{ipsen2026revisiting}.

Theorem~\ref{thm:greedy} extends their bound to blocks, with the blocks as the elements of the ground set.
It needs $\gamma$ only on sets of at most $2k-1$ blocks, so when $n\ge2k$ the matrix $\mA$ need not have full column rank, although it must have at least $(2k-1)b$ rows.
In Example~\ref{ex:sixbysix}, $\gamma$ is small because a few blocks are nearly dependent.

For $k=b=2$, Example~\ref{ex:sixbysix} attains the bound of Theorem~\ref{thm:greedy}, with its constant $1-(1-1/k)^k=3/4$, up to a factor that depends only on $\varepsilon$, with and without a prior.
Without one, $\mA=\mX$ and $\gamma=\sigma_{\min}(\mX)\sim\delta\,((1-\varepsilon^2)/2)^{1/2}$ as $\delta\to0$, and the theorem gives $\vol(\mX_G)/\Vmax_2\ge\gamma/\Vmax_2^{1/4}$, which \eqref{eq:sixratio} attains up to the factor $\sqrt2\,(1-\varepsilon^2)^{-3/4}$.
With the prior, $\mA=[\alpha\mX;\mI]$, block greedy still takes block~1 first, as $\vol(\mA_1)\ge1+\alpha^2>\vol(\mA_2)=(1+2\alpha^2+(1-\varepsilon^2)\alpha^4)^{1/2}$.
As $\delta\to0$, the ratio of the volume of its selection to that of $\{2,3\}$ levels off at
\begin{equation}\label{exeq:floor}
\rho(\alpha)=\frac{(1+\alpha^2)\sqrt{1+2\alpha^2}}{1+2\alpha^2+(1-\varepsilon^2)\alpha^4}
\ \sim\ \frac{\sqrt2}{(1-\varepsilon^2)\,\alpha}\qquad(\alpha\to\infty)
\end{equation}
(Figure~\ref{fig:res-sharp}(b)), which attains the guarantee with $\gamma=1$ up to the same factor $\sqrt2\,(1-\varepsilon^2)^{-3/4}$ as $\alpha\to\infty$.
For $\delta$ small enough, depending on $\alpha$, the selection $\{2,3\}$ is the best one whenever $\rho(\alpha)<1$, which holds for every $\alpha$ if $\varepsilon^2\le1/2$ and for all large $\alpha$ otherwise.
We do not claim that the bound is attained for other values of $k$ and $b$.

\subsection{Singular value bounds for block selections}\label{ssec:block-singular-values}

For single columns, a local volume criterion gives a way to find a rank-revealing QR factorization~\cite{gu_efficient_1996,damle_how_2024}.
The criterion limits how much the volume of the selected columns can increase when one of them is exchanged for another.
A selection of $k$ blocks has $kb$ columns, but the columns within a block cannot be exchanged individually.
What singular value bounds can we obtain when the selection must keep whole blocks?

We write $\mu_{k,n} \ge 1$ for a factor that depends only on the budget $k$, the total number $n$ of blocks, and their common width $b$ (suppressed in the subscript).
We ask whether a selection $S$ of $k$ blocks satisfies the leading and residual bounds at order $k$,
\begin{align}
\sigma_j(\mPi_S\mA) &\ge \mu_{k,n}^{-1}\sigma_j(\mA),
& 1 \le j \le k, \label{eq:brr1}\\
\sigma_j(\mA - \mPi_S\mA) &\le \mu_{k,n}\,\sigma_{k + j}(\mA),
& 1 \le j \le \min(m,nb) - k. \label{eq:brr2}
\end{align}
The leading bounds~\eqref{eq:brr1} ask how much of each of the first $k$ singular values the projection retains.
The residual bounds~\eqref{eq:brr2} compare what the projection misses with the error in a best rank-$k$ approximation.
For single columns, strong rank-revealing QR supplies both bounds with a factor polynomial in the dimensions of $\mA$~\cite{gu_efficient_1996}.

We can obtain these bounds for blocks by \emph{inflating} a column method.
Suppose the method gives both bounds for its first $k$ pivot columns.
Run it on the $nb$ individual columns, then take blocks in the order in which they first occur in the column permutation until $k$ distinct blocks have been selected.
The resulting selection $S$ contains the first $k$ pivot columns, whose span has orthogonal projector $\mPi_P$.
Since $\mPi_P = \mPi_P\mPi_S$ and $\mI - \mPi_S = (\mI - \mPi_S)(\mI - \mPi_P)$, enlarging the span can only increase the singular values of the projection and decrease those of the residual.
Inflation thus preserves the column method's factor in both bounds.
For strong rank-revealing QR with fixed exchange parameter $f > 1$, the factor is $\mu_{k,n} = \sqrt{1 + f^2 k(nb - k)}$~\cite[Thm.~3.2]{gu_efficient_1996}.

When $b \ge 2$ and $k < n$, neither bound can be guaranteed in general at an order higher than $k$.
To see this, take $k + 1$ orthonormal vectors $\vu_1,\ldots,\vu_{k + 1}$ in $\bbR^{m}$ and form the blocks $[\,\vu_i\ \ 0\ \cdots\ 0\,]$, with all remaining blocks zero.
Any $k$ blocks span at most $k$ dimensions, so the projection has $(k + 1)$st singular value zero while that of $\mA$ is one.
Every selection also leaves out some $\vu_i$, giving a residual of norm one, although $\mA$ itself has an exact approximation of rank $k + 1$.

A selection of maximal block volume can violate the residual bounds even at order $k$.
Theorem~\ref{thm:spike} exhibits $k$ blocks with one strong column apiece (the spikes) and $k$ blocks with $b$ moderate columns apiece (the flat blocks).
On this family the residual bounds require all the spikes, since missing even one leaves a strong column in the residual.
The flat blocks can have larger volume because all $b$ of their columns contribute to the product.

\begin{theorem}[Maximal volume and the residual bounds on a family of spikes]\label{thm:spike}
Let $b \ge 2$, $k \ge 1$ and $n = 2k$.
Given any factor $\mu_{k,2k} \ge 1$, write $\mu = \mu_{k,2k}$ and choose $0 < a < 1/\mu$ and $0 \le \varepsilon < a$.
Let $\mX$ have $k$ \emph{spikes} $\mX_i=[\,\vu_i\mid\varepsilon \vw_i^{(2)}\mid\cdots\mid\varepsilon \vw_i^{(b)}\,]$ and $k$ \emph{flat} blocks $\mX_{k+i}=a\,[\,\vy_i^{(1)}\mid\cdots\mid \vy_i^{(b)}\,]$, $i\le k$, with all $2kb$ vectors orthonormal, and let $S_{\rm sp}$ and $S_{\rm fl}$ be the sets of spikes and of flat blocks.
\begin{enumerate}
\item[\emph{(i)}] For $\mA=\mX$, the selection $S_{\rm sp}$ satisfies \eqref{eq:brr2} with factor $1$, and every $S\ne S_{\rm sp}$ violates it at $j=1$ for the factor $\mu$.
So every rule that guarantees \eqref{eq:brr2} with factor $\mu$ returns $S_{\rm sp}$.
If $a^b>\varepsilon^{b-1}$, Algorithm~\ref{alg:blockqr} and the maximizer of $\vol(\mA_S)$ return $S_{\rm fl}$, and $\vol(\mA_{S_{\rm sp}})/\Vmax_k=(\varepsilon^{b-1}/a^b)^k$, which tends to $0$ as $a\to0$ with $\varepsilon=a^3$.
\item[\emph{(ii)}] For $\mA=[\alpha\mX;\mI]$ with $\varepsilon=0$ and $\alpha>\alpha_0:=\max\{a^{-2},\,((\mu^2-1)/(1-\mu^2a^2))^{1/2}\}$, the selections are as in (i), and
\[
\frac{\log\vol(\mA_{S_{\rm sp}})}{\log\Vmax_k}
=\frac{\log(1+\alpha^2)}{b\,\log(1+\alpha^2a^2)}
\ \xrightarrow[\ \alpha\to\infty\ ]{}\ \frac1b .
\]
\end{enumerate}
\end{theorem}

\begin{proof}
The columns of $\mX$ are orthogonal, and so are those of $[\alpha\mX;\mI]$.
Hence $\mPi_S\mA$ consists of the blocks in $S$ and zeros, the residual of a block outside $S$ is the block itself, and singular values and volumes come from column norms.
Let $c_1>c_a>c_\varepsilon$ be the norms of the columns of type $\vu$, $\vy$ and $\vw$: $(1,a,\varepsilon)$ in (i) and $((1+\alpha^2)^{1/2},(1+\alpha^2a^2)^{1/2},1)$ in (ii).
Then the singular values of $\mA$ are $c_1$ ($k$ times), $c_a$ ($kb$ times) and $c_\varepsilon$ ($k(b-1)$ times).
The residual $\mA-\mPi_{S_{\rm sp}}\mA$ consists of the flat blocks and zeros, so its nonzero singular values are $c_a$ ($kb$ times), and $S_{\rm sp}$ satisfies \eqref{eq:brr2} with factor $1$.
If $S\ne S_{\rm sp}$, some spike is not selected, so $\|\mA-\mPi_S\mA\|_2=c_1$, while $\sigma_{k+1}(\mA)=c_a$.
The ratio $c_1/c_a$ exceeds $\mu$ because $a<1/\mu$ in (i), and because $\alpha^2>(\mu^2-1)/(1-\mu^2a^2)$ in (ii).
The volume of a selection is the product of the block volumes $c_1c_\varepsilon^{\,b-1}$ (spike) and $c_a^{\,b}$ (flat).
A flat block has the larger volume, by assumption in (i), and in (ii) because $(1+\alpha^2a^2)^b\ge1+2\alpha^2a^2+\alpha^4a^4>1+\alpha^2$ for $\alpha\ge a^{-2}$.
So $\Vmax_k=c_a^{\,kb}$ is attained by $S_{\rm fl}$, which Algorithm~\ref{alg:blockqr}, whose residuals are the blocks themselves, also returns.
The ratios follow from $\vol(\mA_{S_{\rm sp}})=(c_1c_\varepsilon^{\,b-1})^k$.
\end{proof}

Without a prior, the spikes can have arbitrarily small volume relative to the flat blocks, as part~(i) shows.
With the prior in part~(ii), the $k$ spikes contribute one growing singular value per block as $\alpha$ increases, while the flat blocks contribute $b$ per block.
Consequently the fraction of optimal information gain retained by the spikes tends to $1/b$.

Inflated strong rank-revealing QR also gives a small volume on the family of Example~\ref{ex:sixbysix}.
The two columns of $\mX_1$ are orthogonal with norm $\sqrt{1 + \delta^2}$, and every other column has unit norm.
QRCP picks the two columns of $\mX_1$ first, and no exchange increases their volume.
Inflation must therefore select block~1 and one of the other two blocks.
Either selection satisfies the residual bounds with $\mu_{2,3} = \sqrt{1 + 8f^2}$ for block width $b = 2$, yet its fraction~\eqref{eq:sixratio} of the best volume tends to zero with $\delta$.

With the prior, the residual bounds give a volume guarantee in terms of the spectrum of $\alpha\mX$.

\begin{corollary}[What the residual bounds buy]\label{cor:cert}
Suppose $\mA = [\alpha\mX;\mI]$ carries a prior, and let $q = \min(k,n - k)$.
If $S$ consists of $k$ blocks and satisfies \eqref{eq:brr2} with factor $\mu_{k,n}$, then
\[
\vol(\mA_S)\ \ge\ \mu_{k,n}^{-qb}\,\frac{\Phi_k(\alpha\mX)}{\Phi_{k+qb}(\alpha\mX)}\,\Vmax_k .
\]
\end{corollary}

\begin{proof}
Write $\mu = \mu_{k,n}$.
Let $S^\star$ be optimal and $D:=S^\star\setminus S$, so $|D|\le q$.
As in the proof of Theorem~\ref{thm:bound}, $\Vmax_k\le\vol(\mA_S)\,\vol\bigl((\mI-\mPi_S)\mA_D\bigr)$.
The $|D|b\le qb\le nb-k$ columns of $(\mI-\mPi_S)\mA_D$ are columns of $\mA-\mPi_S\mA$, so by interlacing and \eqref{eq:brr2} their volume is at most $\prod_{i\le|D|b}\mu\,\sigma_{k+i}(\mA)\le\mu^{qb}\prod_{i=k+1}^{k+qb}\sigma_i(\mA)$, because $\mu\ge1$ and $\sigma_i(\mA)\ge1$.
Since $\sigma_i(\mA)=(1+\sigma_i(\alpha\mX)^2)^{1/2}$ for $i\le nb$, the last product is $\Phi_{k+qb}(\alpha\mX)/\Phi_k(\alpha\mX)$.
\end{proof}

\begin{table}[htb]
\centering
\caption{Guarantees of the form $\vol(\mA_S)\ge\omega_{k,n,b}\,g(\mX,\alpha)\,\Vmax_k$ for $\mA=[\alpha\mX;\mI]$.
Here $q=\min(k,n-k)$, $d=\min\{bq,\rank\mX\}$ and $d'=\min\{kb,\rank\mX\}$.}
\label{tab:guarantees}
\small
\begin{tabular}{@{}llll@{}}
\toprule
Selections & $\omega_{k,n,b}$ & $g(\mX,\alpha)$ & Source\\
\midrule
every $S$ with $|S|=k$ & $1$ & $\Phi_d(\alpha\mX)^{-1}$, sharp & Thms.~\ref{thm:bound}, \ref{thm:summary}\\
$S$ satisfying \eqref{eq:brr2} & $\mu_{k,n}^{-qb}$ & $\Phi_k(\alpha\mX)/\Phi_{k+qb}(\alpha\mX)$ & Cor.~\ref{cor:cert}\\
block greedy & $1$ & $\Phi_{d'}(\alpha\mX)^{-(1-1/k)^k}$ & Thm.~\ref{thm:greedy}, Lem.~\ref{lem:upper}(iii)\\
\bottomrule
\end{tabular}
\end{table}

Table~\ref{tab:guarantees} puts the three results in the template~\eqref{eq:template}.
The bound for every selection uses the largest $qb$ singular values of $\mA$, whose product is $\Phi_d(\alpha\mX)$.
Corollary~\ref{cor:cert} shifts this product to singular values $k + 1$ through $k + qb$, at the cost of a factor $\mu_{k,n}^{-qb}$ in the guarantee.
On the spike family with the prior, these $qb$ singular values are precisely the column norms of the flat blocks.
Their product is $\Vmax_k$, so the corollary gives only $\vol(\mA_S) \ge \mu_{k,2k}^{-qb}$ there.

For block greedy, Theorem~\ref{thm:greedy} bounds the loss in log-volume by $(1 - 1/k)^k\log\Vmax_k$.
Using $\Vmax_k \le \Phi_{d'}(\alpha\mX)$ gives the last row of the table.
Here the product can have up to $kb$ factors, whereas the bound for every selection uses at most $qb$.
The indices $d$ and $d'$ coincide when $k \le n/2$ and can differ for larger budgets.

Inflating a column method supplies both singular value bounds at order $k$.
It remains open to decide whether those bounds should enter a definition of rank revelation for blocks, and what such a definition should ask of the selected volume.

\section{Block volume in the \texorpdfstring{$\star_{\mM}$}{*M}-product}\label{sec:starM}

A matrix whose blocks all have width $b$ can be arranged as a third-order tensor, with one tubal column per block.
In a $\star_\mM$ algebra this tensor is a matrix over tubes of length $b$.
A selection of $k$ blocks then has $k$ singular tubes.
How does a volume defined through these tubes compare with the matrix volume of the selected blocks?

For a selection of at most $m/b$ blocks, tubal volume bounds block volume from above for every orthogonal transform.
If the selected columns are independent, equality holds precisely when the transform simultaneously diagonalizes all pairwise products $\mA_i^\top\mA_j$ of selected blocks (Section~\ref{sec:starM-vol}).
For a single block there is always such a transform.
Section~\ref{sec:starM-rules} applies this observation to the residuals that determine the block-greedy pivots.

\subsection{Block matrices as tensors and the \texorpdfstring{$\star_{\mM}$}{*M}-product}\label{sec:starM-bg}

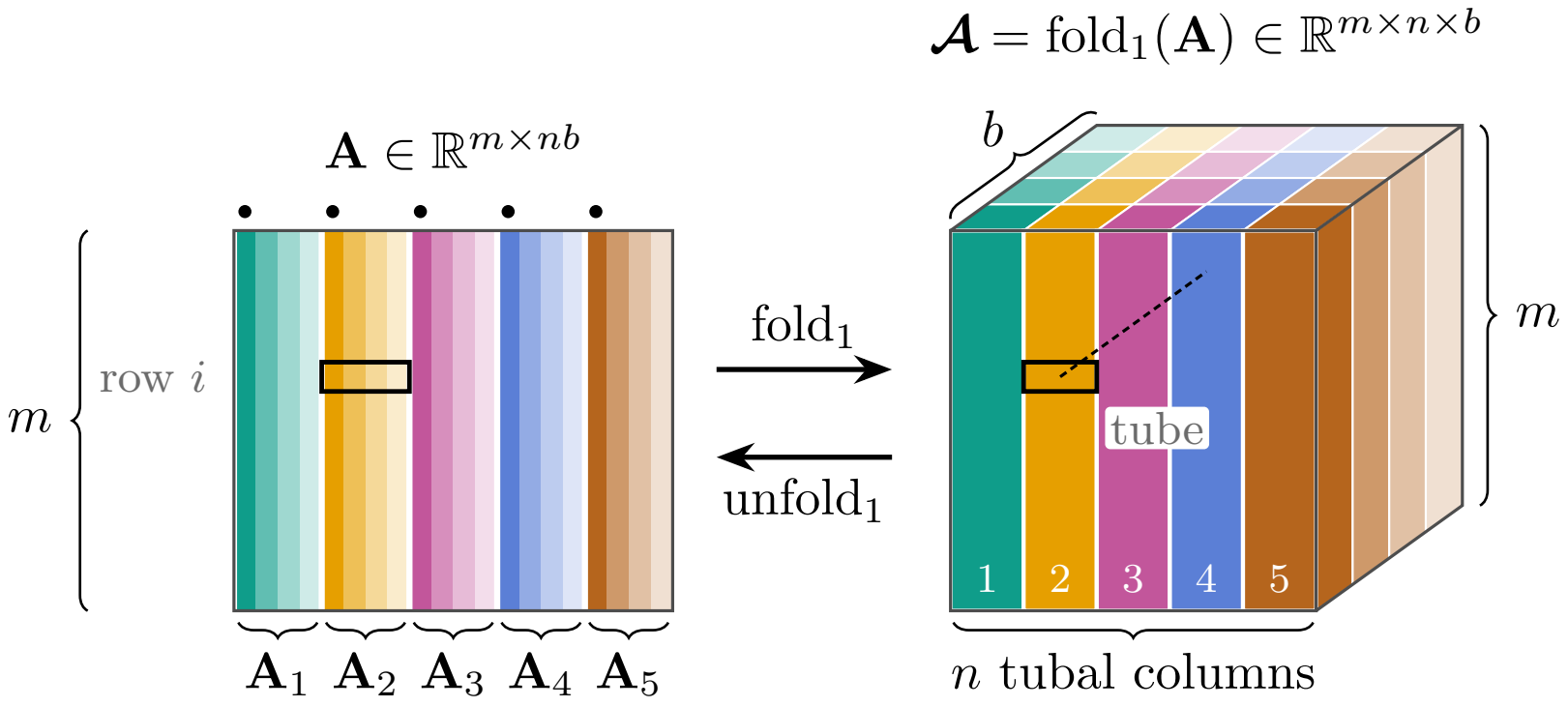
\begin{figure}[tbp]
  \centering
\begin{tikzpicture}[x=1cm,y=1cm]
  \def\H{2.6}      
  \def\w{0.15}     
  \def\cw{0.5}     
  \def\Dx{0.25}\def\Dy{0.18}  
  \def\irow{0.9}   
  \def\rh{0.2}     
  \begin{scope}
    \foreach \j/\c in {1/blk1,2/blk2,3/blk3,4/blk4,5/blk5}{
      \foreach \l/\t in {1/\tintone,2/\tinttwo,3/\tintthree,4/\tintfour}{
        \pgfmathsetmacro{\xa}{((\j-1)*4+\l-1)*\w}
        \fill[\c!\t] (\xa,-\H) rectangle ++(\w,\H);
      }
      \draw[white, line width=1.2pt] ({(\j-1)*4*\w},-\H) -- ++(0,\H);
      \draw[brace, decoration={mirror}] ({(\j-1)*4*\w+0.03},-\H-0.08) -- ({\j*4*\w-0.03},-\H-0.08)
        node[midway, below=2pt, lbl] {$\mA_{\j}$};
      \node[circle, fill=black, inner sep=0.9pt] at ({((\j-1)*4+0.5)*\w},0.13) {};
    }
    \draw[frame] (0,-\H) rectangle (20*\w,0);
    \draw[black, line width=0.9pt] (4*\w,-\irow-\rh) rectangle (8*\w,-\irow);
    \node[note, anchor=east] at (-0.05,-\irow-\rh/2) {row $i$};
    \node[lbl, anchor=south] at (10*\w,0.28) {$\mA\in\mathbb{R}^{m\times nb}$};
    \draw[brace] (-1.0,-\H) -- (-1.0,0) node[midway, left=3pt, lbl] {$m$};
  \end{scope}
  \begin{scope}[shift={(20*\w+0.3,0)}]
    \draw[opthick] (0,-0.95) -- (1.2,-0.95) node[midway, above, lbl] {$\fold_1$};
    \draw[opthick] (1.2,-1.55) -- (0,-1.55) node[midway, below, lbl] {$\unfold_1$};
  \end{scope}
  \begin{scope}[shift={(20*\w+1.9,0)}]
    \foreach \j/\c in {1/blk1,2/blk2,3/blk3,4/blk4,5/blk5}{
      \foreach \l/\t in {1/\tintone,2/\tinttwo,3/\tintthree,4/\tintfour}{
        \fill[\c!\t, draw=white, line width=0.4pt]
          ({(\j-1)*\cw+(\l-1)*\Dx},{(\l-1)*\Dy}) -- ++(\cw,0) -- ++(\Dx,\Dy) -- ++(-\cw,0) -- cycle;
      }
    }
    \foreach \l/\t in {1/\tintone,2/\tinttwo,3/\tintthree,4/\tintfour}{
      \fill[blk5!\t, draw=white, line width=0.4pt]
        ({5*\cw+(\l-1)*\Dx},{(\l-1)*\Dy}) -- ++(\Dx,\Dy) -- ++(0,-\H) -- ++(-\Dx,-\Dy) -- cycle;
    }
    \foreach \j/\c in {1/blk1,2/blk2,3/blk3,4/blk4,5/blk5}{
      \fill[\c, draw=white, line width=0.8pt] ({(\j-1)*\cw},-\H) rectangle ++(\cw,\H);
      \node[font=\scriptsize, text=white] at ({(\j-0.5)*\cw},-\H+0.22) {$\j$};
    }
    \draw[frame] (0,-\H) rectangle (5*\cw,0)
      (0,0) -- (4*\Dx,4*\Dy) -- ++(5*\cw,0) -- ++(0,-\H) -- ++(-4*\Dx,-4*\Dy)
      (5*\cw,0) -- ++(4*\Dx,4*\Dy);
    \draw[black, line width=0.9pt] (\cw,-\irow-\rh) rectangle (2*\cw,-\irow);
    \draw[black, line width=0.6pt, dash pattern=on 1.5pt off 1pt] (1.5*\cw,-\irow-\rh/2) -- ++(4*\Dx,4*\Dy);
    \node[note, anchor=west, fill=white, inner sep=1pt, rounded corners=1pt] at (2*\cw+0.05,-\irow-\rh-0.25) {tube};
    \draw[brace] (5*\cw+4*\Dx+0.12,4*\Dy) -- (5*\cw+4*\Dx+0.12,4*\Dy-\H)
      node[midway, right=3pt, lbl] {$m$};
    \draw[brace, decoration={mirror}] (0.02,-\H-0.08) -- (5*\cw-0.02,-\H-0.08)
      node[midway, below=2pt, lbl] {$n$ tubal columns};
    \draw[brace] (0,0.08) -- (4*\Dx,4*\Dy+0.08) node[midway, above left=0pt, lbl] {$b$};
    \node[lbl, anchor=south] at (2.5*\cw+2*\Dx,4*\Dy+0.28) {$\tA=\fold_1(\mA)\in\mathbb{R}^{m\times n\times b}$};
  \end{scope}
\end{tikzpicture}
  \caption{Folding a block matrix with $n=5$ blocks of width $b=4$ into a tensor.
  Each block $\mA_j$ becomes the tubal column $\tA(:,j,:)$ (one color), row $i$ of $\mA_j$ becomes the tube $\tA(i,j,:)$ (outlined), and the $\ell$th column of every block becomes the frontal slice $\tA(:,:,\ell)$ (one tint).
  The front face of the tensor is the frontal slice $\ell=1$, which collects the columns marked $\bullet$.}
  \label{fig:starM-fold}
\end{figure}

Let $\mA$ be the block matrix of Section~\ref{ssec:setup-problem}.
Its \textit{fold} is the $m\times n\times b$ tensor $\tA=\fold_1(\mA)$ with entries $\tA(i,j,\ell)=\mA_j(i,\ell)=\mA\big(i,(j-1)b+\ell\big)$, and $\unfold_1$ is the inverse map.
Block $\mA_j$ becomes the \textit{tubal column} $\tA(:,j,:)$, row $i$ of $\mA_j$ becomes the \textit{tube} (mode-3 fiber) $\tA(i,j,:)$, and the \textit{frontal slice} $\tA(:,:,\ell)=\mA(:,\,\ell:b:nb)$ collects the $\ell$th column of every block (Figure~\ref{fig:starM-fold}).
Up to a permutation of its columns, $\unfold_1$ is the mode-1 unfolding of Kolda and Bader~\cite{kolda2009TensorDecompositions}.

Two tensor operations act on whole blocks, and the $\star_\mM$-product is built from them.
For a tensor $\tA$ with $p$ frontal slices and a $p\times p$ matrix $\mM$, the \textit{mode-3 product} multiplies every tube by $\mM$, so that $(\tA\times_3\mM)(i,j,:)=\mM\,\tA(i,j,:)$.
For a folded block matrix, $p$ equals $b$.
Since the tube $\tA(i,j,:)$ holds row $i$ of $\mA_j$, the product $\tA\times_3\mV^\top$ with a $b\times b$ matrix $\mV$ replaces each block $\mA_j$ by $\mA_j\mV$.
The \textit{facewise product} multiplies matching frontal slices, $(\tA\Delta\tB)(:,:,\ell)=\tA(:,:,\ell)\,\tB(:,:,\ell)$.
If $\mS$ has $m$ columns and $\stack_3^b(\mS)$ denotes the tensor whose $b$ frontal slices all equal $\mS$, then $\stack_3^b(\mS)\Delta\tA$ replaces each block $\mA_j$ by $\mS\mA_j$.

Let $\mM$ be an invertible real $p\times p$ matrix.
The \textit{$\star_\mM$-product} of real tensors $\tA$ and $\tB$ of sizes $m\times n\times p$ and $n\times n'\times p$ is the $m\times n'\times p$ tensor
\begin{equation}\label{eq:starM-product}
  \tA\star_\mM\tB=\big((\tA\times_3\mM)\,\Delta\,(\tB\times_3\mM)\big)\times_3\mM^{-1}.
\end{equation}
That is, the product moves both tensors to the \textit{transform domain}, where $\widetilde{\tA}=\tA\times_3\mM$, multiplies them facewise there, and moves the result back with $\mM^{-1}$.
When $\mM$ is the identity, the $\star_\mM$-product is the facewise product.
The $\star_\mM$-product is usually considered with complex $\mM$~\cite{kernfeld2015tensor}, and taking $\mM$ to be the discrete Fourier transform (DFT) matrix $\mF$ gives the t-product ($\star_\mF$-product) of Kilmer and Martin~\cite{kilmer2011factorization}.
We consider real $\mM$.
One real orthogonal choice is the discrete cosine transform (DCT-II) matrix~\cite{strang1999discrete}.

The \textit{transpose} $\tA^\top$ of a tensor transposes every frontal slice.
We call a real $m\times m\times p$ tensor $\tQ$ \textit{orthogonal} if every frontal slice of $\tQ\times_3\mM$ is an orthogonal matrix.
Since the transpose commutes with $\times_3$, this holds if and only if $\tQ^\top\star_\mM\tQ=\tI=\tQ\star_\mM\tQ^\top$, where $\tI=\stack_3^p(\mI_m)\times_3\mM^{-1}$ is the identity of the $\star_\mM$-product~\cite{kernfeld2015tensor}.

Every real $m\times k\times p$ tensor $\tA$ has a \textit{$\star_\mM$-SVD} $\tA=\tU\star_\mM\tS\star_\mM\tV^\top$, computed from an SVD of every frontal slice of $\widetilde{\tA}$~\cite{kernfeld2015tensor}.
Here $\tU$ and $\tV$ are orthogonal tensors of sizes $m\times m\times p$ and $k\times k\times p$, and $\tS$ is an $m\times k\times p$ tensor with diagonal frontal slices.
The \textit{singular tubes} of $\tA$ are $\vs_i=\tS(i,i,:)$ for $i=1,\dots,\min\{m,k\}$, and in the transform domain they list the singular values of the frontal slices of $\widetilde{\tA}$:
\begin{equation}\label{eq:starM-tubes}
  \mM\vs_i=\big(\sigma_i(\widetilde{\tA}(:,:,1)),\dots,\sigma_i(\widetilde{\tA}(:,:,p))\big).
\end{equation}
The singular tubes depend on $\mM$, while the singular values of $\unfold_1(\tA)$ do not, and Section~\ref{sec:starM-vol} compares the two.

\subsection{Tubal volume and block volume}\label{sec:starM-vol}

For a set $S$ of block indices, let $\tA_S = \tA(:,S,:)$ denote the tensor of selected tubal columns.
Its unfolding $\mA_S$ has the block volume defined in Section~\ref{ssec:setup-problem}.
To measure $\tA_S$ in the $\star_\mM$ algebra, we take the product of the transformed entries of its singular tubes.

\begin{definition}[Tubal volume]\label{def:starM-vol}
Let $\mM$ be an invertible real $b\times b$ matrix.
For a tube $\va$ in $\bbR^b$, let $\volM(\va) = \prod_{\ell=1}^{b}\big|(\mM\va)_\ell\big|$.
The \textit{tubal volume} of a real $m\times k\times b$ tensor $\tA$ with singular tubes $\vs_1,\dots,\vs_{\min\{m,k\}}$ is
\[
  \volM(\tA)=\prod_{i=1}^{\min\{m,k\}}\volM(\vs_i).
\]
\end{definition}

The entries of $\mM\vs_i$ are the $i$th singular values of the frontal slices of $\widetilde{\tA}=\tA\times_3\mM$, so collecting the factors of $\volM(\tA)$ by slice gives the first identity below.
For a single block $\mB$ with $b$ columns, frontal slice $\ell$ of $\fold_1(\mB)\times_3\mM$ is the vector $\mB\mM^\top\ve_\ell$, where $\ve_\ell$ is column $\ell$ of $\mI_b$; its only singular value is its norm, and this gives the second:
\begin{equation}\label{eq:starM-facewise}
  \volM(\tA)=\prod_{\ell=1}^{b}\vol\big(\widetilde{\tA}(:,:,\ell)\big),
  \qquad
  \volM\big(\fold_1(\mB)\big)=\prod_{\ell=1}^{b}\|\mB\mM^\top\ve_\ell\|_2 .
\end{equation}
Tubal volume behaves simply under three changes of coordinates.

\begin{proposition}[Changes of coordinates]\label{prop:starM-vol-coords}
Let $\mM$ be an invertible $b\times b$ matrix, and let $\tA$ be a real $m\times n\times b$ tensor.
\begin{enumerate}
  \item[(i)] If $\tQ_1$ and $\tQ_2$ are orthogonal tensors of sizes $m\times m\times b$ and $n\times n\times b$, then $\volM(\tQ_1\star_\mM\tA\star_\mM\tQ_2)=\volM(\tA)$.
  \item[(ii)] If $n$ is at most $m$ and $\mZ$ is a real matrix with $m$ orthonormal columns, then $\volM\big(\stack_3^b(\mZ)\,\Delta\,\tA\big)=\volM(\tA)$.
  \item[(iii)] If $\mT$ is an invertible $b\times b$ matrix, then $\volM(\tA\times_3\mT)=\operatorname{Vol}_{\mM\mT}(\tA)$.
\end{enumerate}
\end{proposition}

\begin{proof}
Each part follows from~\eqref{eq:starM-facewise} once we identify the frontal slices of the transform.
(i) The transform of $\tQ_1\star_\mM\tA\star_\mM\tQ_2$ has frontal slices $\widetilde{\tQ}_1(:,:,\ell)\,\widetilde{\tA}(:,:,\ell)\,\widetilde{\tQ}_2(:,:,\ell)$, and the outer factors are orthogonal matrices, so each slice keeps its volume.
(ii) Facewise multiplication by $\stack_3^b(\mZ)$ commutes with $\times_3\mM$, so the transform of $\stack_3^b(\mZ)\Delta\tA$ has frontal slices $\mZ\widetilde{\tA}(:,:,\ell)$.
These have the singular values of $\widetilde{\tA}(:,:,\ell)$, because $\mZ^\top\mZ=\mI$ and both matrices have $n$ singular values.
(iii) The two sides agree because $(\tA\times_3\mT)\times_3\mM=\tA\times_3(\mM\mT)$.
\end{proof}

Part~(i) is the analog of the invariance of matrix volume under orthogonal factors.
Part~(ii) holds for every transform at once, and part~(iii) absorbs an invertible change of tube coordinates into the transform.
Next, we use Fischer's inequality to compare the two volumes when $\mM$ is orthogonal.

\begin{theorem}[Tubal volume bounds block volume]\label{thm:starM-fischer}
Let $\mM$ be an orthogonal $b\times b$ matrix, and let $S$ be a subset of $[n]$ with $|S|b\le m$.
\begin{enumerate}
  \item[(i)] The block volume is at most the tubal volume: $\vol(\mA_S)\le\volM(\tA_S)$.
  \item[(ii)] If $\mA_S$ has full column rank, then equality holds in (i) if and only if $\mM\mA_i^\top\mA_j\mM^\top$ is diagonal for all $i$ and $j$ in $S$.
  Under the same assumption, some orthogonal $\mM$ attains equality if and only if the Gram blocks $\mA_i^\top\mA_j$, for $i$ and $j$ in $S$, are symmetric and commute with one another.
  \item[(iii)] For a single block, equality can always be attained.
  If $\mB$ is a real $m\times b$ matrix with $m\ge b$ and thin SVD $\mB=\mU\mSigma\mV^\top$, then
  \[
    \vol(\mB)=\min_{\mM}\ \volM\big(\fold_1(\mB)\big),
  \]
  where the minimum is over orthogonal $b\times b$ matrices, and $\mM=\mV^\top$ attains it.
\end{enumerate}
\end{theorem}

\begin{proof}
We regroup the columns of $\mA_S$ by frontal slice in the transform domain and apply Fischer's inequality.
Let $\mH_\ell=\widetilde{\tA}_S(:,:,\ell)$, where $\widetilde{\tA}_S=\tA_S\times_3\mM$.
Then $\mH=[\mH_1\ \cdots\ \mH_b]$ equals $\mA_S(\mI_{|S|}\otimes\mM^\top)\mP_{\mathrm{sh}}$, where $\mP_{\mathrm{sh}}$ is the perfect shuffle that gathers the $\ell$th column of every block.
The factor $(\mI_{|S|}\otimes\mM^\top)\mP_{\mathrm{sh}}$ is orthogonal, so $\vol(\mA_S)^2=\det(\mH^\top\mH)$.
The positive semidefinite matrix $\mH^\top\mH$ has diagonal blocks $\mH_\ell^\top\mH_\ell$, so Fischer's inequality~\cite{horn_matrix_2013} and~\eqref{eq:starM-facewise} give
\[
  \det(\mH^\top\mH)\le\prod_{\ell=1}^{b}\det(\mH_\ell^\top\mH_\ell)=\volM(\tA_S)^2.
\]
This proves (i).
If $\mA_S$ has full column rank, then so does $\mH$, and equality holds if and only if the off-diagonal blocks $\mH_\ell^\top\mH_{\ell'}$ vanish.
Entry $(i,j)$ of $\mH_\ell^\top\mH_{\ell'}$ is $\ve_\ell^\top\mM\mA_i^\top\mA_j\mM^\top\ve_{\ell'}$, so these blocks vanish exactly when every $\mM\mA_i^\top\mA_j\mM^\top$ is diagonal.
For the second claim of (ii), suppose every $\mM\mA_i^\top\mA_j\mM^\top$ is a diagonal matrix $\mD_{ij}$.
Then $\mA_i^\top\mA_j=\mM^\top\mD_{ij}\mM$ is symmetric, and these matrices commute because the $\mD_{ij}$ do.
Conversely, a commuting family of real symmetric matrices is diagonalized by a single orthogonal matrix~\cite{horn_matrix_2013}.
For (iii), part (i) with $\tA=\fold_1(\mB)$ and $S=\{1\}$ shows that $\vol(\mB)$ is at most the tubal volume in every orthogonal transform.
When $\mM=\mV^\top$, the columns of $\mB\mM^\top=\mU\mSigma$ have norms $\sigma_1,\dots,\sigma_b$, so~\eqref{eq:starM-facewise} gives $\volM(\fold_1(\mB))=\prod_\ell\sigma_\ell=\vol(\mB)$.
\end{proof}

For a single block $\mB$, Fischer's inequality reduces to Hadamard's inequality for the columns of $\mB\mM^\top$.
A transform whose rows are right singular vectors of $\mB$ makes those columns orthogonal.
For several blocks whose concatenation has full column rank, equality requires the same transform to diagonalize every Gram block.
In particular, a nonsymmetric cross-product $\mA_i^\top\mA_j$ rules out equality for every orthogonal transform.

\subsection{Pivot rules in the \texorpdfstring{$\star_{\mM}$}{*M}-product}\label{sec:starM-rules}

Block greedy chooses its permutation $\pi$ by comparing residual block volumes in the original matrix.
Once the pivots have been chosen, its factorization $\mA(\mP \otimes \mI_b) = \mQ\mR$, with $\mP = \mI_n(:,\pi)$, can be expressed in any $\star_\mM$ algebra.
Indeed, the same permutation and the same orthogonal matrix act on every frontal slice of the folded matrix.
Facewise multiplication by a stack of identical slices commutes with the transform, which gives
\[
  \tA \star_\mM \tP = \tQ \star_\mM \tR, \qquad
  \tP = \stack_3^b(\mP) \times_3 \mM^{-1}, \qquad
  \tQ = \stack_3^b(\mQ) \times_3 \mM^{-1},
\]
where $\tR = \fold_1(\mR)$.
Every transformed slice of $\tQ$ equals $\mQ$, so $\tQ$ is orthogonal in this algebra.

The $\star_\mM$-QR factorizations of Kilmer, Martin and Perrone~\cite[Theorem 8.1]{kilmer2008third} and Hao \textit{et al.}~\cite{hao2013facial} factor each transformed frontal slice separately.
Their triangular factor is upper triangular in every transformed slice, while the triangular structure of the block QR factorization is in the first $kb$ columns of the unfolding $\mR$.

Theorem~\ref{thm:starM-fischer}(iii) applies to each residual block that Algorithm~\ref{alg:blockqr} scores.
In the first display below, $\pi_j$ denotes the index in position $j$ when the candidates are scored, before the swap at step $t$.
The selected index $\pi_t$ in the second display is the one placed at position $t$ by that swap.

\begin{corollary}[Block greedy scores by the smallest tubal volume]\label{cor:starM-scores}
Run Algorithm~\ref{alg:blockqr} with $kb\le m$, write $S_t=\{\pi_1,\dots,\pi_t\}$ with $S_0=\emptyset$, and suppose that $\mA_{S_{k-1}}$ has full column rank.
At step $t$, the score of the block in a trailing position $j$ is
\[
  \vol(\mC_j)=\min_{\mM}\ \volM\big(\fold_1\big((\mI-\mPi_{S_{t-1}})\mA_{\pi_j}\big)\big),
\]
where the minimum is over orthogonal $b\times b$ matrices.
The selected blocks satisfy
\[
  \vol(\mA_{S_k})=\prod_{t=1}^{k}\operatorname{Vol}_{\mM_t}\!\big(\fold_1(\mB_t)\big),
  \qquad \mB_t=(\mI-\mPi_{S_{t-1}})\mA_{\pi_t},
\]
where the rows of the orthogonal matrix $\mM_t$ are right singular vectors of $\mB_t$.
\end{corollary}

\begin{proof}
Both claims apply Theorem~\ref{thm:starM-fischer}(iii) to residual blocks, which are real $m\times b$ matrices with $m\ge b$.
The score is $\vol((\mI-\mPi_{S_{t-1}})\mA_{\pi_j})$ by~\eqref{eq:greedy-score}, which applies because $\mA_{S_{t-1}}$ is a column submatrix of $\mA_{S_{k-1}}$.
Iterating~\eqref{eq:vol-chain} gives $\vol(\mA_{S_k})=\prod_t\vol(\mB_t)$.
\end{proof}

The minimizing transform depends on both the candidate block $\mA_{\pi_j}$ and the step in the process which selects that block.
Under the hypotheses of the corollary, $\mB_t=\mQ({:},J_t)\,\mR(J_t,J_t)$ with $J_t=\{(t-1)b+1,\dots,tb\}$, so right singular vectors of the $b\times b$ diagonal block $\mR(J_t,J_t)$ can serve as the rows of $\mM_t$.
The two pivot rules for $\star_\mM$-QR factorizations that we compare with in Section~\ref{sec:demos} instead fix a transform, and they score a block through the frontal slices of $\widetilde{\tA}=\tA\times_3\mM$.

\begin{remark}[Pivoting on the first frontal slice]\label{rem:starM-firstface}
The pivoted $\star_\mM$-QR factorization of Hao \textit{et al.}~\cite[Theorem 6.1]{hao2013facial} takes its permutation from Businger--Golub pivoting on $\widetilde{\tA}(:,:,1)$.
This \textit{first-slice} rule scores block $j$ by the norm of column $j$ of the first frontal slice, after the selected columns of that slice are projected out.
At the first step, this score is $\|\mA_j\mM^\top\ve_1\|_2$, a single factor of the tubal volume of block $j$ in~\eqref{eq:starM-facewise}.
For $\mM=\mF$, and for the DCT, the first row of $\mM$ is constant, so the first frontal slice is proportional to the sum of the columns of each block, and the rule sees each block only through that sum.
Index selection in the $\star_{\mathbf F}$-product has also been studied through a tensor
version of the discrete empirical interpolation method~\cite{CFB:2024:ttensor-DEIM} and through
randomized sampling of lateral slices for t-CUR decompositions~\cite{tarzanagh2018fast}.
\end{remark}

\begin{remark}[Pivoting on all frontal slices]\label{rem:starM-allfaces}
The \textit{tube-norm} rule uses every frontal slice.
It factors all frontal slices of $\widetilde{\tA}$ in parallel, projecting each slice against its own selected columns, and at each step it selects the trailing tubal column of largest Frobenius norm.
To the best of our knowledge, the tube-norm rule has not appeared in the literature.
\end{remark}

For a prescribed orthogonal transform, the tubal volume of a selection is an upper bound on its block volume.
The first-slice and tube-norm rules choose pivots from slice residuals in that prescribed transform.
Block greedy chooses by residual block volume, so its pivot sequence needs no choice of transform.

For matrix columns, rank-revealing factorizations compare the singular values of a projection and its residual with those of the original matrix.
What comparisons between singular tubes would serve this purpose for a selection of tubal columns?

\section{Demonstrations}\label{sec:demos}

On synthetic matrices and meteorological tower data, we compare block greedy and four other pivot rules with the optimum at each budget where we can enumerate it, and with the best selection found elsewhere.
In an experiment design problem we fit a model to simulated data from each selection and measure how well it predicts circuits that were held out.

Block greedy and block-Frobenius QRCP use the same block QR factorization (Section~\ref{ssec:setup-greedy}).
A third matrix rule, \emph{vectorized QRCP}, treats each block as a vector and applies column pivoting to $[\operatorname{vec}(\mA_1),\ldots,\operatorname{vec}(\mA_n)]$.
It selects by distance from the span of the selected vectors in $\bbR^{mb}$, using the Gram matrix with entries $\operatorname{tr}(\mA_i^\top \mA_j)$.
Its initial scores are the block Frobenius norms.
For the synthetic matrices and tower data, we apply LAPACK's \texttt{dgeqp3} to the vectorized blocks~\cite{LAPACK99}.

For the first-slice and tube-norm rules of Section~\ref{sec:starM-rules}, we use an orthonormal type-II discrete cosine transform (DCT) so the slice factorizations use real arithmetic.
The transform acts along the columns within each block, in the order given for each problem below.
The code for constructing the synthetic matrices, processing the tower records, and running the gate set tomography demonstration is available at \url{https://github.com/mtscott/block-rank-revealers}.

\subsection{Synthetic problems}\label{sec:exp-synthetic}
\begin{figure}[!hp]
  \centering
  \includegraphics[width=0.9\textwidth]{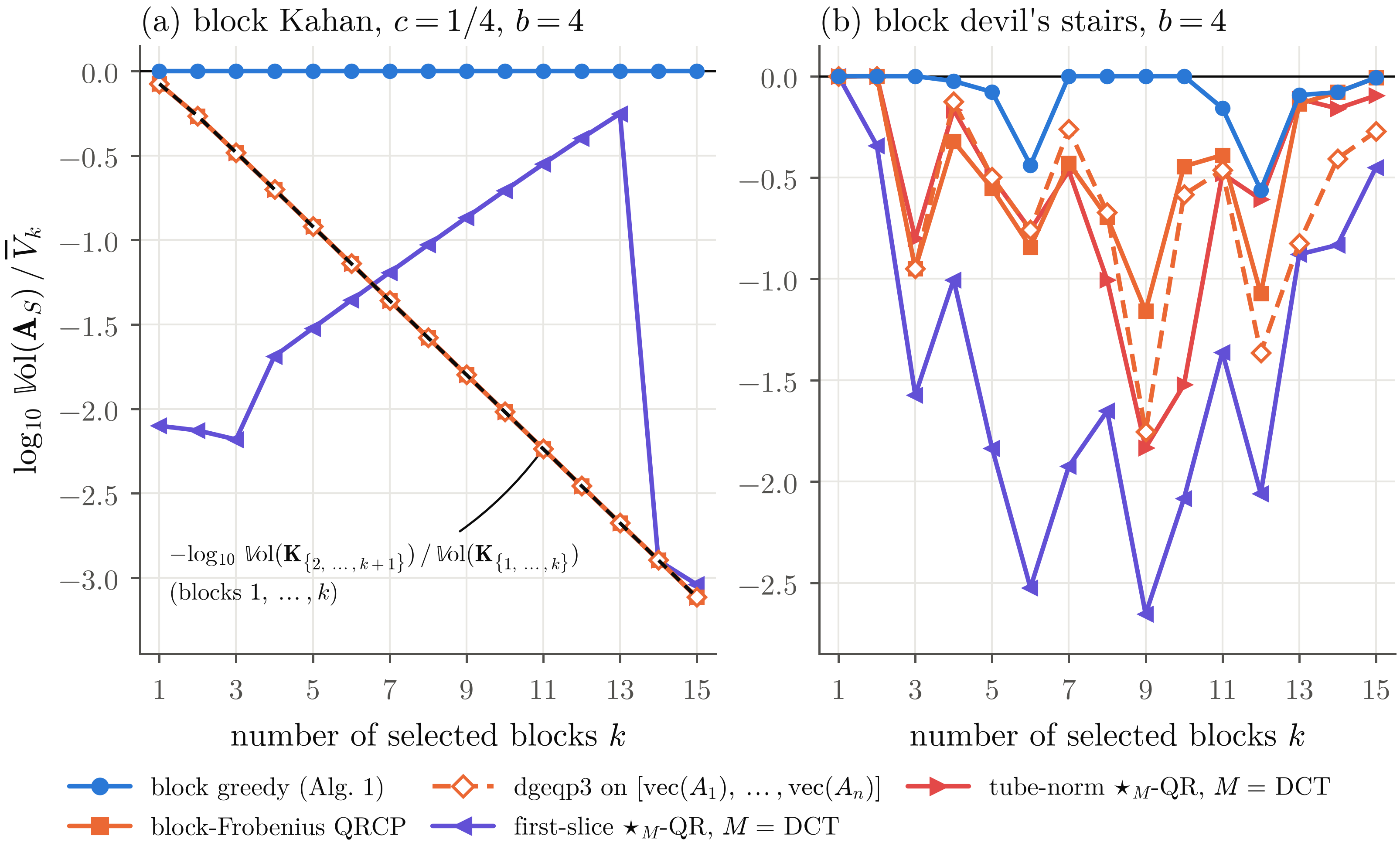}
\caption{Volume relative to the enumerated optimum on (a) block Kahan and (b) the block devil's stairs. The dashed line in (a) gives the relative volume of the first $k$ blocks in their natural order.}
  \label{fig:exp-toy}
\end{figure}

Each synthetic matrix has 16 blocks of four consecutive columns.
We enumerate every subset to compute the maximum volume $\Vmax_k$ at each budget.
Figure~\ref{fig:exp-toy} compares the methods on two matrices used to test pivoted QR~\cite{Demmel2015CARRQR,grigori_randomized_2025}.

The Kahan matrix lets us follow the effect of the first pivot through the entire ordering.
For block Kahan~\cite{Kahan1966}, we form the $64 \times 64$ matrix $\mK = \mS(\mI - c\mU)$, where $\mS = \operatorname{diag}(1,s,\ldots,s^{63})$, $c = 1/4$, $s = \sqrt{1 - c^2}$, and $\mU$ has ones above the diagonal and zeros elsewhere.
Following MATLAB's \texttt{gallery('kahan')}, we add $25(65 - i)2^{-52}$ to diagonal entry $i$.

For the block devil's stairs~\cite{Stewart1999QLP}, we form a $3000 \times 64$ matrix with singular values at five levels from $1$ to $10^{-8}$, decreasing by a factor of $100$ at each step.
Each of the four largest levels has multiplicity twelve and the smallest has multiplicity sixteen.
We obtain the left and right singular vectors by QR factorization of independent standard Gaussian matrices (random seed 7).

On block Kahan, block greedy skips the first block and selects blocks $2,\ldots,k+1$, attaining the optimum at all 15 nontrivial budgets.
Block-Frobenius QRCP, vectorized QRCP and tube-norm pivoting take blocks $1,\ldots,k$ in order.
At 15 blocks the two selections differ by 3.1 orders of magnitude in volume.

On the devil's stairs, block greedy itself misses the optimum.
It attains the maximum volume at seven of the 15 budgets and falls short by as much as 0.56 orders of magnitude.
Table~\ref{tab:exp-losses} gives the largest loss for each rule.

\subsection{Perdig\~ao atmospheric tower data}\label{sec:exp-perdigao}

The Perdig\~ao campaign instrumented a double-ridge valley in central Portugal with meteorological towers~\cite{Fernando2019Perdigao}.
We use the NCAR/EOL quality-controlled five-minute surface-flux records from 1 May to 15 June 2017 (tilt corrected, version~1.2)~\cite{EOL2021PerdigaoISFS}.
The sonic anemometers at 10\,m record the wind components $u,v,w$ and the sonic temperature $T_s$ together.
Of the 48 towers, 37 have all four channels present in at least 90\% of the 13,248 records.
Restricting to times with complete measurements across the retained towers leaves 9,428 records.
We center each channel at each tower and divide by its population standard deviation.

The first two problems compare selections of tower records by volume, and the third measures information gain under a Gaussian model.
Each has one block per tower.
Problem (i) takes the four channels in the order $u,v,w,T_s$.
Problem (ii) appends four second moments from each five-minute interval, in the order $\overline{w'w'},\overline{u'w'},\overline{w'T_s'},\overline{T_s'T_s'}$.
Problem (iii) takes the four-channel matrix of (i) divided by $\sqrt{9428}$ as $\mX$ and uses the augmentation of Section~\ref{ssec:setup-prior} with $\alpha = 3$.
Here $\mX^\top\mX$ is the empirical channel correlation matrix.
The log-volume of a selection gives the information gained about this Gaussian field by observing the selected channels with independent noise of standard deviation $1/3$ in standardized units.

We enumerate the optimum at eight budgets, selecting one to four towers or omitting one to four.
At each of the other 28 budgets, we take the largest volume found across methods and starting towers as the reference $\widehat V_k$.
A loss measured against this reference is a lower bound on the loss to the optimum.

Standardization gives every tower the same initial Frobenius norm within each problem, including after the orthogonal DCT.
Block-Frobenius QRCP, vectorized QRCP and tube-norm pivoting therefore tie across all towers at the first step.
We run each of these rules from each starting tower and take the median volume separately at each budget.

\begin{figure}[!tp]
  \centering
  \includegraphics[width=0.9\textwidth]{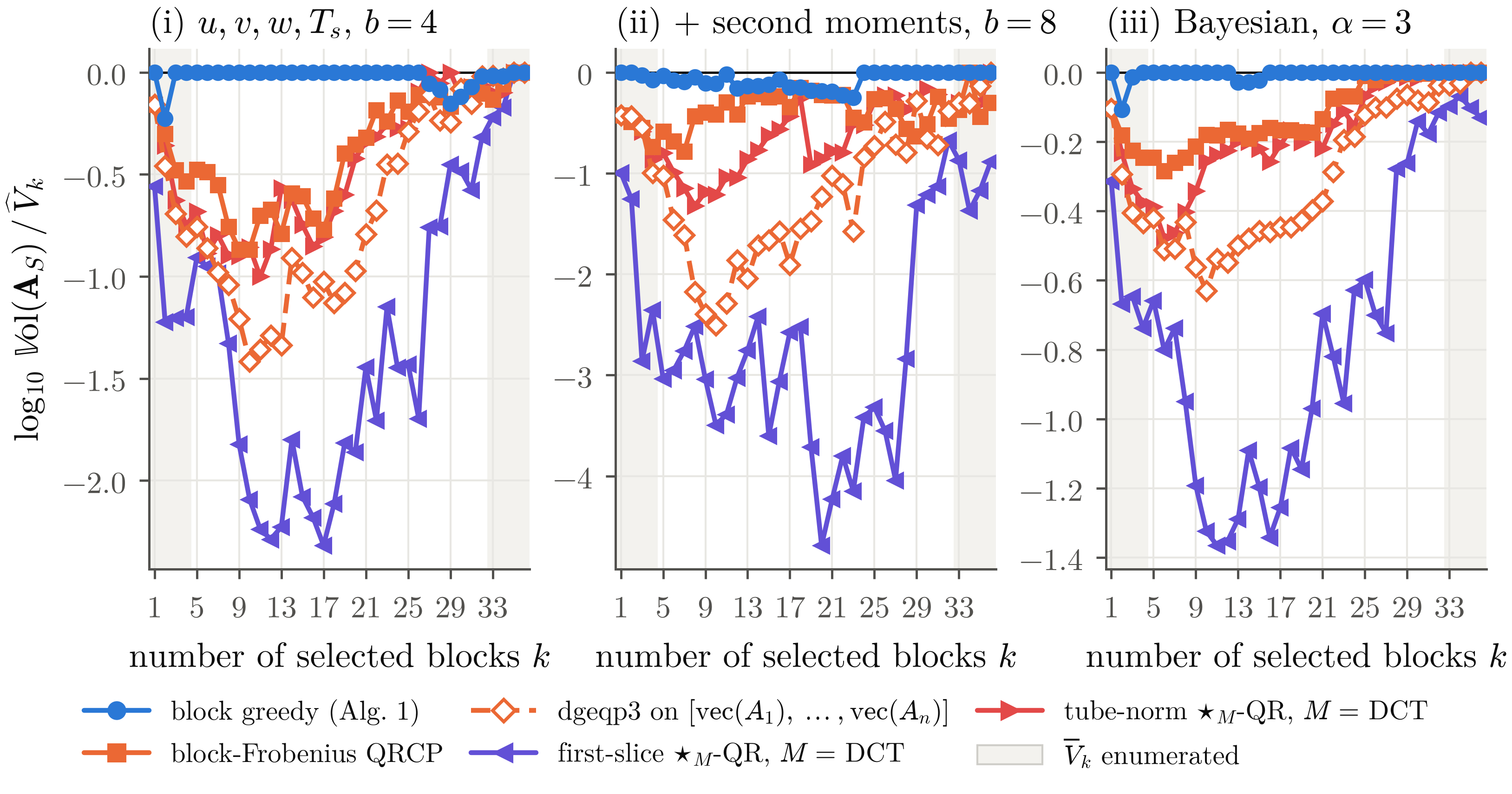}
\caption{Volume of the selected towers relative to the best volume found on the four-channel (i), eight-channel (ii) and Bayesian (iii) problems.
  Gray columns mark the eight budgets where enumeration gives the optimum.
  Curves for the three rules with tied first pivots give the pointwise median over all 37 starting towers.}
  \label{fig:exp-perdigao}
\end{figure}

Block greedy attains the optimum at five of the eight enumerated budgets on (i), six on (ii) and six on (iii) (Figure~\ref{fig:exp-perdigao}).
Its largest losses at those budgets are 0.23, 0.07 and 0.11 orders of magnitude, respectively.
At 56 of the 84 remaining problem--budget pairs, block greedy attains the largest volume found.
At the other pairs its largest losses to the best selection found are 0.15, 0.25 and 0.03 orders on (i), (ii) and (iii), respectively.

On the eight-channel problem, at every budget from five to 23 towers block-Frobenius QRCP finds a larger volume than block greedy from at least one starting tower.
The median over starts does so only at 19 and 22 towers, by less than 0.01 orders of magnitude.
On the four-channel problem the median tube-norm volume exceeds that of block greedy at 27 through 29 towers, by up to 0.15 orders of magnitude.

\begin{table}[!ht]
  \centering\small
\caption{Largest loss in orders of magnitude, $\max_k \log_{10}\!\big(\widehat V_k / \vol(\mA_{S_k})\big)$, where $S_k$ is the selection at budget $k$ and $\widehat V_k$ is the optimum where enumerated and the best volume found elsewhere.
  For rules with tied first pivots the maximum is taken over the pointwise median losses across starting towers. Parentheses give the largest loss from any start.
  The dagger restricts the worst-set comparison to the eight enumerated tower budgets. The final row counts the enumerated optima attained by block greedy.}
  \label{tab:exp-losses}
  \setlength{\tabcolsep}{4.2pt}\setlength{\abovetopsep}{4pt}
\begin{tabular}{@{}lrr@{\hspace{1.6em}}rrr@{}}
\toprule
 & \multicolumn{2}{c}{synthetic (\S\ref{sec:exp-synthetic})} & \multicolumn{3}{c@{}}{Perdig\~ao (\S\ref{sec:exp-perdigao})}\\
\cmidrule(r{1.6em}){2-3}\cmidrule(l){4-6}
method & Kahan & stairs & (i) & (ii) & (iii)\\
\midrule
block greedy (Alg.~\ref{alg:blockqr}) & \textbf{0.00} & \textbf{0.56} & \textbf{0.23} & \textbf{0.25} & \textbf{0.11}\\
block-Frobenius QRCP & 3.11 & 1.16 & 0.87 (1.47) & 0.78 (1.96) & 0.28 (0.60)\\
\texttt{dgeqp3} on $\operatorname{vec}(\mA_j)$ & 3.11 & 1.75 & 1.42 (1.95) & 2.50 (4.05) & 0.63 (1.02)\\
\addlinespace[2pt]
\multicolumn{6}{@{}l}{pivoted $\star_{\mM}$-QR factorizations, $\mM=$ DCT:}\\
\quad first-slice~\cite{hao2013facial} & 3.04 & 2.65 & 2.32 & 4.69 & 1.37\\
\quad tube-norm (Remark~\ref{rem:starM-allfaces}) & 3.11 & 1.83 & 1.00 (1.64) & 1.32 (2.63) & 0.48 (0.75)\\
\midrule
random $k=200$-set (median) & 5.2 & 2.4 & 8.7 & 11.6 & 3.8\\
worst $k$-set, $\underline V_k$ & 11.9 & 4.6 & 7.7$^{\dagger}$ & 10.9$^{\dagger}$ & 2.9$^{\dagger}$\\
\midrule
greedy attains $\overline V_k$ & 15/15 & 7/15 & 5/8 & 6/8 & 6/8\\
\bottomrule
\end{tabular}
\end{table}

\begin{figure}[h]
  \centering
  \includegraphics[width=\textwidth]{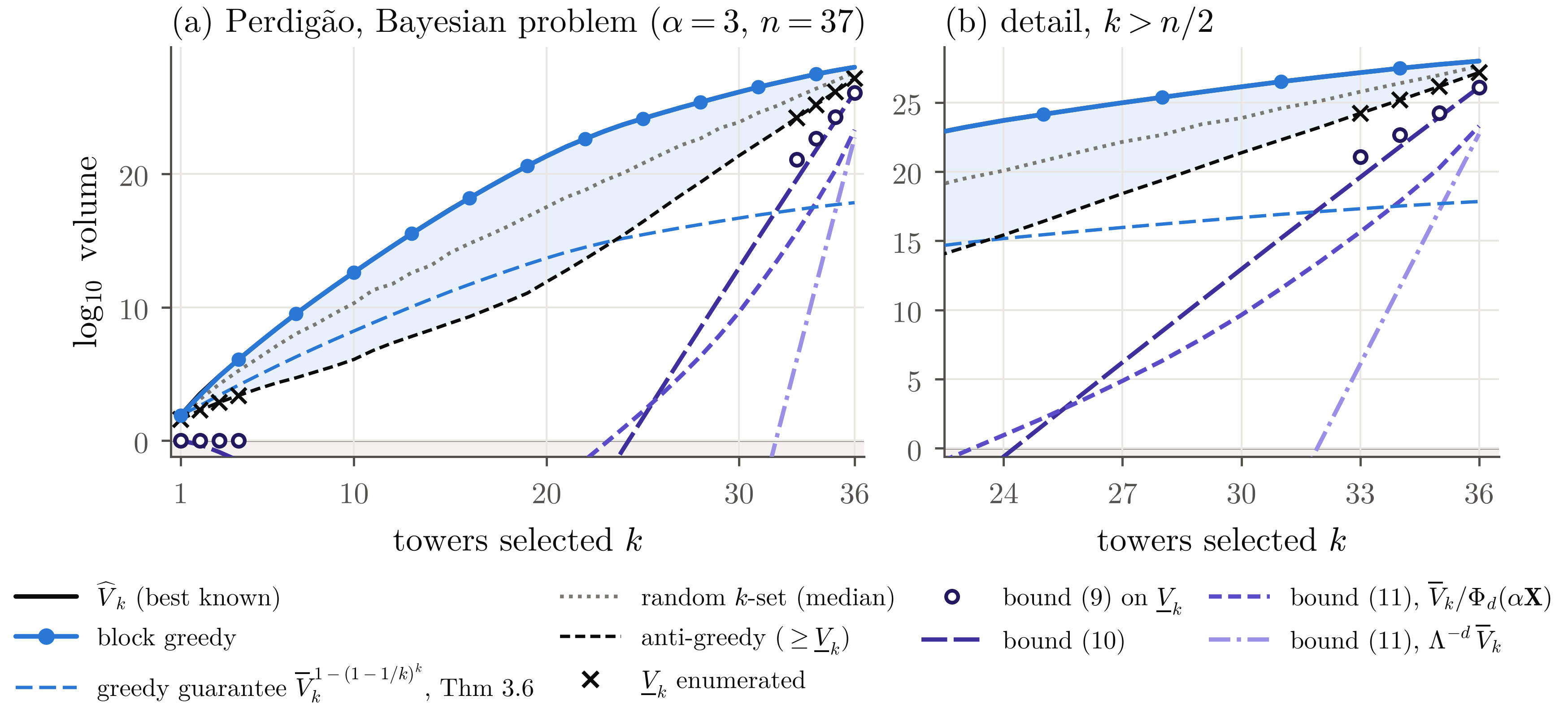}
  \caption{Base-10 log-volumes for the Bayesian tower problem.
  Anti-greedy adds the tower with the least volume gain.
  The shaded band extends from anti-greedy to the best volume found, and the dotted curve gives the median of 200 random sets at each budget.
  We use the best volume found in the numerators and plot~\eqref{eq:inst} where its denominator is known.
  The dashed blue curve in the legend gives the greedy guarantee of Theorem~\ref{thm:greedy}.}
  \label{fig:towerDataTheory}
\end{figure}

Figure~\ref{fig:towerDataTheory} compares two kinds of lower bound on the Bayesian problem.
The bounds of Theorem~\ref{thm:bound} apply to \emph{every} selection.
Through 23 towers, the ones we can evaluate give at most the prior floor of one, although at 19 towers the best and worst volumes differ by at least 9.5 orders of magnitude.
Through 18 towers the floor follows directly from~\eqref{eq:inst}, since $q = k$.

The dashed blue curve gives a lower bound on the log-volume attained by \emph{block greedy}.
We multiply $\log_{10}\widehat V_k$ by the finite-budget factor $1 - (1 - 1/k)^k$ of Theorem~\ref{thm:greedy}.
At one tower this factor is one and the curve equals the enumerated optimum, above the random median.
From two through 23 towers the curve lies above anti-greedy and below the random median.

\FloatBarrier

\subsection{Circuit selection for gate set tomography}\label{sec:exp-gst}

Gate set tomography (GST) estimates the gates of a quantum processor, together with its state preparation and measurement~\cite{Nielsen2021GST}.
GST entails running many simple programs called \emph{circuits}.
When an $n$-qubit processor executes a circuit it returns one (and only one) sample from a distribution over all $2^n$ bitstrings.
A \emph{model} of that processor is a function that accepts a circuit and returns the distribution over length-$n$ bitstrings.
Fitting models to data helps us characterize the errors in the noisy quantum computers of our physical world.
All else equal, we prefer when we get equally good predictions while fitting to fewer circuits.

\paragraph{Our hypothesis class}
Here we consider 3-qubit GST with all-to-all connectivity.
The processor has three types of gates for each qubit: idle gate and rotations by $\pi/2$ about the $x$ and $y$ axes.
Each of the three directed edges has an idle gate and a controlled-NOT.
We give each of these 15 gates its own Lindblad error generator, for 1,548 parameters in all.
State preparation and measurement are fixed at their ideal values.

\paragraph{Our circuit pool}
GST experiment designs are typically graded by depth, which is the maximum number of gate layers among the considered circuits.
The circuits are chosen from a pool by Fisher information analysis~\cite{Rudinger2023TwoQubitGST,Ostrove2023NearMinimal}.
Each circuit repeats a short sequence of gate layers, between a few layers that vary the preparation and the measurement.
The repeated sequence is a \emph{germ power}, and repetition amplifies small errors in its gates~\cite{BlumeKohout2017GST,Nielsen2021GST}.

We construct 15,402 candidate circuits in pyGSTi~\cite{Nielsen2020-rd}, with germ powers of depth at most 32.
In 7,554 of them, the \emph{single-edge} circuits, a two-qubit circuit runs on one directed edge and a one-qubit circuit on the remaining qubit.
The other 7,848 are \emph{multi-edge} circuits: their germ powers apply controlled-NOT gates on more than one edge, so they can entangle all three qubits.
We hold out 1,540 candidates chosen uniformly at random.
Every selection is made from the remaining 13,862.

\begin{figure}[!t]
  \centering
  \includegraphics[width=\textwidth]{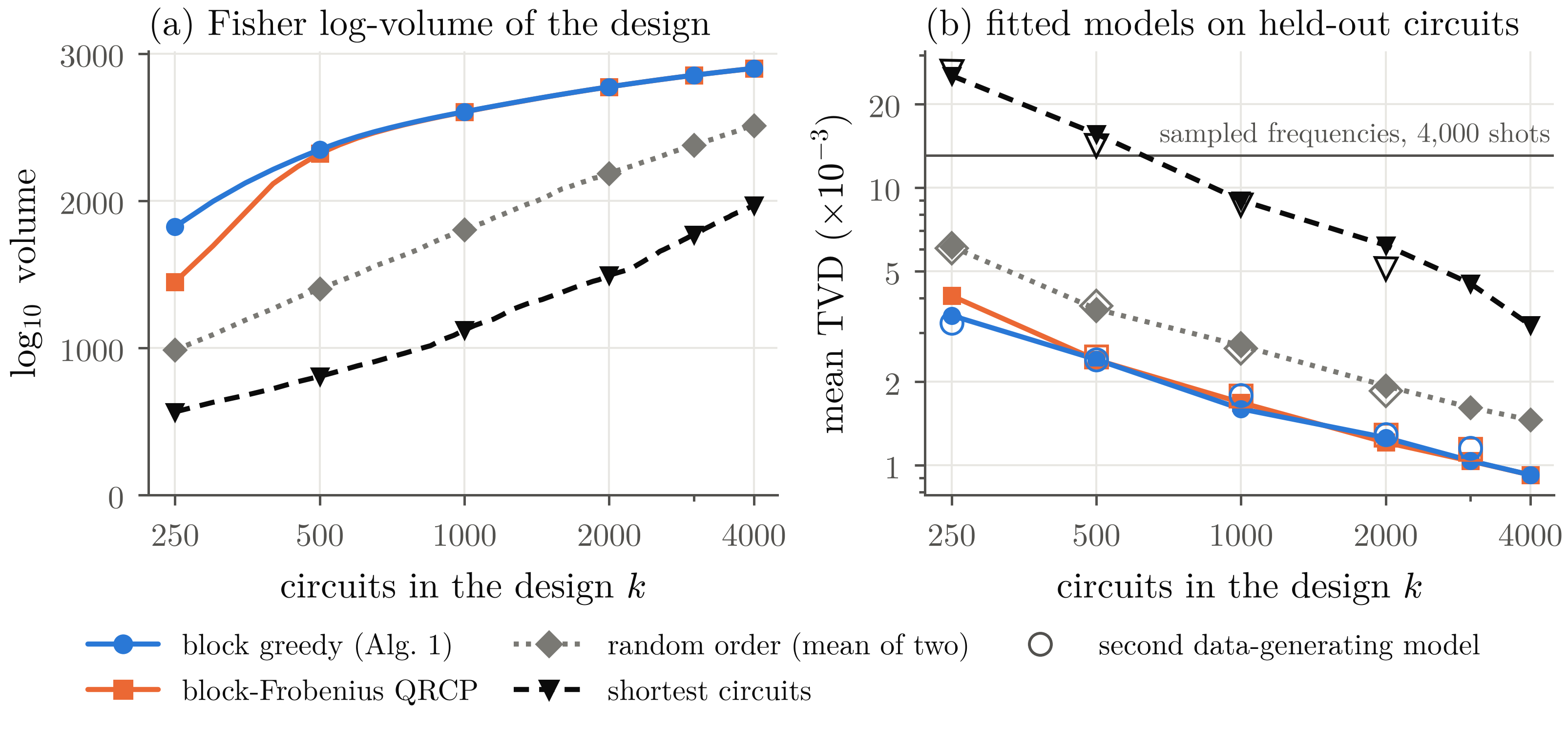}
  \caption{Circuit designs for three-qubit GST.
  (a) Fisher log-volume of the first $k$ circuits of each ordering.
  (b) Mean total variation distance between the model fitted to those circuits and the data-generating model, over the 1,540 held-out circuits.
  Open markers show a second data-generating model.
  The horizontal line is the same distance for the frequencies observed in 4,000 shots of a circuit.}
  \label{fig:exp-gst}
\end{figure}

\paragraph{How we select circuits from the pool}
We compare four orderings of the candidate circuits.
The first $k$ circuits of an ordering form its \emph{design}, for six budgets $k$ from 250 to 4,000.
The first ordering takes the candidates from shortest to longest.
This is our baseline, the result of truncating a GST experiment at a maximum depth.
The second is uniformly random.
Block greedy and block-Frobenius QRCP give the other two.

These pivot rules act on the sensitivities of the outcome probabilities to the parameters.
The parameters are unknown when circuits are chosen, so we compute the sensitivities at a \emph{design point}, a model in which every gate has a small error.
Write $p_{c,o}$ for the probability at the design point that circuit $c$ returns outcome $o$, one of the bitstrings from 000 to 111.
Circuit $c$ contributes a block $\mX_c$ of eight columns to a matrix $\mX$.
Its column for outcome $o$ is $\nabla p_{c,o} / \sqrt{p_{c,o}}$, with the gradient taken in the parameters.
With this scaling, $\mX_c\mX_c^\top$ is the Fisher information from one run, or \emph{shot}, of circuit $c$~\cite{Ostrove2023NearMinimal}.
We apply the pivot rules to the matrix $\mA = [\alpha\mX;\mI]$ of Section~\ref{ssec:setup-prior}, with $\alpha = 10$.
The information gain from one shot of each circuit in a selection $S$ is then, in base 10,
\[
  \log_{10}\vol(\mA_S)
  = \tfrac12\log_{10}\det\!\left(\mI + \alpha^{2}\, \mX_S\mX_S^\top\right),
\]
which we call the \emph{Fisher log-volume} of $S$.

\paragraph{Simulation details}
The data for a design are 4,000 simulated shots of each of its circuits.
They come from a model in the family we fit, so its preparation and measurement are ideal.
Its gate errors are drawn at random, independently of the design point, with generator infidelity $10^{-3}$ for one-qubit gates and idles and $10^{-2}$ for controlled-NOT gates.
These are comparable to the errors at the design point, and they reflect the current state-of-the-art in quantum computer engineering.
We fit the 1,548 parameters by maximum likelihood, using pyGSTi's iterative GST fit with its default optimizer settings and starting from the ideal gates.
The \emph{total variation distance} (TVD) of two outcome distributions is half the $\ell_1$ distance between them.

We score a fitted model by its TVD from the data-generating model, averaged over the held-out circuits. We designed this demonstration interactively with Claude Fable 5.2 (Anthropic), which also wrote the code that builds the circuit pool, computes the sensitivities and runs and scores the fits; we checked the code and its results.

\begin{table}[!ht]
  \centering\small
  \caption{The data of Figure~\ref{fig:exp-gst} for the first data-generating model.
  The random columns average two random orders.
  The standard error of each TVD over the held-out circuits is at most 5\% of its value.}
  \label{tab:gst-heldout}
  \setlength{\abovetopsep}{4pt}
  \begin{tabular}{@{}r@{\hspace{1.4em}}rrrr@{\hspace{2em}}rrrr@{}}
    \toprule
     & \multicolumn{4}{c@{\hspace{2em}}}{Fisher log-volume} & \multicolumn{4}{c@{}}{held-out TVD ($\times 10^{-3}$)} \\
    \cmidrule(r{2em}){2-5}\cmidrule{6-9}
    $k$ & greedy & Frobenius & random & shortest & greedy & Frobenius & random & shortest \\
    \midrule
    250  & 1823 & 1448 &  986 &  565 & 3.46 & 4.07 & 6.13 & 25.30 \\
    500  & 2348 & 2321 & 1402 &  806 & 2.40 & 2.40 & 3.65 & 15.61 \\
    1000 & 2605 & 2603 & 1805 & 1122 & 1.60 & 1.68 & 2.70 &  9.00 \\
    2000 & 2774 & 2774 & 2186 & 1495 & 1.26 & 1.21 & 1.93 &  6.20 \\
    3000 & 2852 & 2852 & 2376 & 1770 & 1.04 & 1.04 & 1.62 &  4.52 \\
    4000 & 2899 & 2899 & 2512 & 1970 & 0.92 & 0.92 & 1.46 &  3.20 \\
    \bottomrule
  \end{tabular}
\end{table}

\paragraph{Analysis of results}
Figure~\ref{fig:exp-gst} and Table~\ref{tab:gst-heldout} show the Fisher log-volume of each design and the held-out TVD of its fitted model.
At every budget the two quantities rank the rules alike: the two pivot rules, then a random order, then the shortest circuits.
With 500 circuits block greedy does better than the 4,000 shortest candidates, and with 1,000 it matches a random selection of 3,000.
The poor showing of the shortest circuits is to be expected, since the 4,000 shortest candidates have at most seven layers and so little repetition.

The two pivot rules part ways at 250 circuits.
There block-Frobenius QRCP takes 223 single-edge circuits, and block greedy takes 84.
A single-edge circuit samples a product of a four-outcome and a two-outcome distribution, so its block has rank at most four.
Every multi-edge block has rank seven.
The information matrix $\mX_S\mX_S^\top$ of the 250 circuits has 790 eigenvalues above $\alpha^{-2}$ for block-Frobenius QRCP and 1,376 for block greedy.
Above that level the data outweigh the prior.

We repeated part of the experiment with a second data-generating model: every ordering through 2,000 circuits, and the pivot rules through 3,000.
Its held-out TVDs are within 18\% of the first model's.
One of its fits, to the 250 circuits of block-Frobenius QRCP, stopped at a poor local maximum of the likelihood (held-out TVD $95 \times 10^{-3}$), and we omit it.

\section{Conclusions}
Block greedy selects the residual block of largest volume, which makes it greedy block
D-optimal design. With a prior, we bounded sharply how far the worst selection can fall
below the best, and block greedy keeps at least a fraction $1-1/e$ of the optimal
information gain; without one, Example~3.5 shows that no fixed fraction of the volume can
be guaranteed. Rank-revealing bounds carry over to blocks only at order $k$, and a
maximum-volume selection can violate them. In the $\star_{\mathbf{M}}$-product, tubal
volume bounds block volume for every orthogonal transform, and its minimum over transforms
is the block-greedy score. In the demonstrations, block greedy stayed within 0.56 orders
of magnitude of the best selection found, and its circuits gave fitted models as accurate
as random selections three times larger.

\FloatBarrier

\section*{Acknowledgments}

This research was initiated at UCLA's Institute for Pure and Applied Mathematics (IPAM) during a week-long workshop in summer 2025.
IPAM is supported by the National Science Foundation (Grant No.~DMS-1925919).

We thank Tammy Kolda (MathSci.ai), Irene Sim\'o Mu\~noz (Cornell University) and Tanya Tafolla (University of California, Merced) for helpful discussions and for their contributions to the project while at IPAM.
We also thank the NSF NCAR Earth Observing Laboratory for making the Perdig\~ao surface-flux data publicly available~\cite{EOL2021PerdigaoISFS}.

J.H.\ was partially supported by NSF CAREER \#2440040.

Sandia National Laboratories is a multimission laboratory managed and operated by National Technology \& Engineering Solutions of Sandia, LLC, a wholly owned subsidiary of Honeywell International Inc., for the U.S. Department of Energy's National Nuclear Security Administration under contract DE-NA0003525.

This paper describes objective technical results and analysis. Any subjective views or opinions that might be expressed in the paper do not necessarily represent the views of the U.S. Department of Energy or the United States Government.

SAND2026-29708O.

\section*{Use of AI tools}
During the preparation of this work, the authors used Claude (Anthropic) and ChatGPT Codex (OpenAI) to review drafts of the manuscript, check the consistency of its text, tables and figures, and draft or edit passages of text.
The authors worked interactively with Claude Fable 5.2 to design the demonstration in Section \ref{sec:exp-gst}, and tasked Claude with writing the necessary code for the demonstration.
The authors reviewed and edited all such material and take full responsibility for the content of the article.

\bibliographystyle{elsarticle-num}
\bibliography{RandNLA,jamie_bib}

@misc{eswar_bayesian_2025,
	title = {Bayesian {D}-{Optimal} {Experimental} {Designs} via {Column} {Subset} {Selection}},
	url = {http://arxiv.org/abs/2402.16000},
	doi = {10.48550/arXiv.2402.16000},
	urldate = {2025-08-11},
	publisher = {arXiv},
	author = {Eswar, Srinivas and Rao, Vishwas and Saibaba, Arvind K.},
	month = apr,
	year = {2025},
	note = {arXiv:2402.16000 [math]},
}

@article{civril_selecting_2009,
	title = {On selecting a maximum volume sub-matrix of a matrix and related problems},
	volume = {410},
	copyright = {https://www.elsevier.com/tdm/userlicense/1.0/},
	issn = {03043975},
	doi = {10.1016/j.tcs.2009.06.018},
	language = {en},
	number = {47-49},
	urldate = {2025-08-11},
	journal = {Theoretical Computer Science},
	author = {Çivril, Ali and Magdon-Ismail, Malik},
	month = nov,
	year = {2009},
	pages = {4801--4811},
}

@misc{grigori_randomized_2025,
	title = {Randomized strong rank-revealing {QR} for column subset selection and low-rank matrix approximation},
	url = {http://arxiv.org/abs/2503.18496},
	doi = {10.48550/arXiv.2503.18496},
	urldate = {2025-08-11},
	publisher = {arXiv},
	author = {Grigori, Laura and Xue, Zhipeng},
	month = mar,
	year = {2025},
	note = {arXiv:2503.18496 [math]},
}

@article{gu_efficient_1996,
	title = {Efficient {Algorithms} for {Computing} a {Strong} {Rank}-{Revealing} {QR} {Factorization}},
	volume = {17},
	issn = {1064-8275},
	url = {https://epubs.siam.org/doi/10.1137/0917055},
	doi = {10.1137/0917055},
	number = {4},
	urldate = {2025-10-04},
	journal = {SIAM Journal on Scientific Computing},
	author = {Gu, Ming and Eisenstat, Stanley C.},
	month = jul,
	year = {1996},
	note = {Publisher: Society for Industrial and Applied Mathematics},
	pages = {848--869},
}

@article{businger_linear_1965,
	title = {Linear least squares solutions by householder transformations},
	volume = {7},
	issn = {0945-3245},
	url = {https://doi.org/10.1007/BF01436084},
	doi = {10.1007/BF01436084},
	language = {en},
	number = {3},
	urldate = {2025-10-04},
	journal = {Numerische Mathematik},
	author = {Businger, Peter and Golub, Gene H.},
	month = jun,
	year = {1965},
	pages = {269--276},
}

@misc{damle_how_2024,
	title = {How to reveal the rank of a matrix?},
	url = {http://arxiv.org/abs/2405.04330},
	doi = {10.48550/arXiv.2405.04330},
	urldate = {2025-10-18},
	publisher = {arXiv},
	author = {Damle, Anil and Glas, Silke and Townsend, Alex and Yu, Annan},
	month = jun,
	year = {2024},
	note = {arXiv:2405.04330 [math]},
}

@article{kolda2009TensorDecompositions,
  title = {Tensor Decompositions and Applications},
  author = {Kolda, Tamara G. and Bader, Brett W.},
  year = {2009},
  month = aug,
  journal = {SIAM Review},
  volume = {51},
  number = {3},
  pages = {455--500},
  issn = {0036-1445},
  doi = {10.1137/07070111X},
}

@article{kilmer2011factorization,
  title={Factorization strategies for third-order tensors},
  author={Kilmer, M. E. and Martin, C. D.},
  journal={Linear Algebra Appl.},
  volume={435},
  number={3},
  pages={641--658},
  year={2011},
  publisher={Elsevier}
}

@article{ipsen2026revisiting,
  title={Revisiting column subset selection through the lens of submodularity},
  author={Ipsen, Ilse CF and Saibaba, Arvind K},
  journal={arXiv preprint arXiv:2607.13823},
  year={2026}
}

@article{Fernando2019Perdigao,
  author  = {Fernando, H. J. S. and Mann, J. and Palma, J. M. L. M. and Lundquist, J. K. and
             Barthelmie, R. J. and Belo-Pereira, M. and Brown, W. O. J. and Chow, F. K. and
             Gerz, T. and Hocut, C. M. and Klein, P. M. and Leo, L. S. and Matos, J. C. and
             Oncley, S. P. and Pryor, S. C. and others},
  title   = {The {Perdig\~ao}: Peering into Microscale Details of Mountain Winds},
  journal = {Bulletin of the American Meteorological Society},
  volume  = {100},
  number  = {5},
  pages   = {799--820},
  year    = {2019},
  doi     = {10.1175/BAMS-D-17-0227.1}
}

@misc{EOL2021PerdigaoISFS,
  author       = {{NSF NCAR Earth Observing Laboratory}},
  title        = {{NCAR/EOL} Quality Controlled 5-minute {ISFS} surface flux data, geographic
                  coordinate, tilt corrected ({Perdig\~ao}), Version 1.2},
  howpublished = {UCAR/NCAR Earth Observing Laboratory, dataset 536.011},
  year         = {2021},
  doi          = {10.26023/ZDMJ-D1TY-FG14}
}

@article{duersch2017randomized,
  title={Randomized QR with column pivoting},
  author={Duersch, Jed A and Gu, Ming},
  journal={SIAM Journal on Scientific Computing},
  volume={39},
  number={4},
  pages={C263--C291},
  year={2017},
  publisher={SIAM}
}

@article{Stewart1999QLP,
  author  = {Stewart, G. W.},
  title   = {The {QLP} Approximation to the Singular Value Decomposition},
  journal = {SIAM Journal on Scientific Computing},
  volume  = {20},
  number  = {4},
  pages   = {1336--1348},
  year    = {1999},
  doi     = {10.1137/S1064827597319519}
}

@article{Demmel2015CARRQR,
  author  = {Demmel, J. W. and Grigori, L. and Gu, M. and Xiang, H.},
  title   = {Communication Avoiding Rank Revealing {QR} Factorization with Column Pivoting},
  journal = {SIAM Journal on Matrix Analysis and Applications},
  volume  = {36},
  number  = {1},
  pages   = {55--89},
  year    = {2015},
  doi     = {10.1137/13092157X}
}

@article{Kahan1966,
  author  = {Kahan, W.},
  title   = {Numerical Linear Algebra},
  journal = {Canadian Mathematical Bulletin},
  volume  = {9},
  number  = {5},
  pages   = {757--801},
  year    = {1966},
  doi     = {10.4153/CMB-1966-083-2}
}

@article{Nemhauser1978,
  author  = {Nemhauser, G. L. and Wolsey, L. A. and Fisher, M. L.},
  title   = {An analysis of approximations for maximizing submodular set functions---{I}},
  journal = {Mathematical Programming},
  volume  = {14},
  number  = {1},
  pages   = {265--294},
  year    = {1978},
  doi     = {10.1007/BF01588971}
}

@article{Nielsen2021GST,
  author  = {Nielsen, Erik and Gamble, John King and Rudinger, Kenneth and Scholten, Travis and
             Young, Kevin and Blume-Kohout, Robin},
  title   = {Gate Set Tomography},
  journal = {Quantum},
  volume  = {5},
  pages   = {557},
  year    = {2021},
  doi     = {10.22331/q-2021-10-05-557}
}

@article{BlumeKohout2017GST,
  author  = {Blume-Kohout, Robin and Gamble, John King and Nielsen, Erik and Rudinger, Kenneth and
             Mizrahi, Jonathan and Fortier, Kevin and Maunz, Peter},
  title   = {Demonstration of qubit operations below a rigorous fault tolerance threshold with
             gate set tomography},
  journal = {Nature Communications},
  volume  = {8},
  pages   = {14485},
  year    = {2017},
  doi     = {10.1038/ncomms14485}
}

@inproceedings{Ostrove2023NearMinimal,
  author    = {Ostrove, Corey and Rudinger, Kenneth and Seritan, Stefan and Young, Kevin and
               Blume-Kohout, Robin},
  title     = {Near-Minimal Gate Set Tomography Experiment Designs},
  booktitle = {2023 IEEE International Conference on Quantum Computing and Engineering (QCE)},
  year      = {2023},
  doi       = {10.1109/QCE57702.2023.00161},
  note      = {arXiv:2308.08781}
}

@misc{Rudinger2023TwoQubitGST,
  author        = {Rudinger, Kenneth M. and Ostrove, Corey I. and Seritan, Stefan K. and
                   Grace, Matthew D. and Nielsen, Erik and Blume-Kohout, Robin J. and Young, Kevin C.},
  title         = {Two-Qubit Gate Set Tomography with Fewer Circuits},
  year          = {2023},
  eprint        = {2307.15767},
  archivePrefix = {arXiv}
}

@book{horn_matrix_2013,
  author    = {Horn, Roger A. and Johnson, Charles R.},
  title     = {Matrix Analysis},
  edition   = {2},
  publisher = {Cambridge University Press},
  year      = {2013}
}

@article{CV95,
  author  = {Chaloner, Kathryn and Verdinelli, Isabella},
  title   = {Bayesian Experimental Design: A Review},
  journal = {Statistical Science},
  volume  = {10},
  number  = {3},
  pages   = {273--304},
  year    = {1995},
  doi     = {10.1214/ss/1177009939}
}

@article{MOHvdG:2017:QR,
  doi = {10.1137/16m1081270},
  url = {https://doi.org/10.1137/16m1081270},
  year = {2017},
  month = jan,
  publisher = {Society for Industrial {\&} Applied Mathematics ({SIAM})},
  volume = {39},
  number = {2},
  pages = {C96--C115},
  author = {P.-G. Martinsson and G. Quintana-Ort{\'\i} and N. Heavner and R. van de Geijn   },
  title = {Householder {QR} Factorization With Randomization for Column Pivoting ({HQRRP})},
  journal = {{SIAM} Journal on Scientific Computing}
}

@book{LAPACK99,
  author    = {Anderson, E. and Bai, Z. and Bischof, C. and Blackford, S. and Demmel, J.
               and Dongarra, J. and Du Croz, J. and Greenbaum, A. and Hammarling, S.
               and McKenney, A. and Sorensen, D.},
  title     = {{LAPACK} Users' Guide}, edition = {Third},
  publisher = {SIAM}, address = {Philadelphia, PA}, year = {1999}}

@misc{BQRRP,
  author = {Melnichenko, Maksim and Murray, Riley and Killian, William and Demmel, James
            and Mahoney, Michael W. and Luszczek, Piotr and Gates, Mark},
  title  = {Anatomy of High-Performance Column-Pivoted {QR} Decomposition},
  note   = {arXiv:2507.00976}, year = {2025}}

@misc{chen2026optimalsensorplacementgaussian,
      title={Optimal Sensor Placement in Gaussian Processes via Column Subset Selection}, 
      author={Jessie Chen and Hangjie Ji and Arvind K. Saibaba},
      year={2026},
      eprint={2601.20781},
      archivePrefix={arXiv},
      primaryClass={math.NA},
      url={https://arxiv.org/abs/2601.20781}, 
}

@INPROCEEDINGS{5717225,
  author={Shamaiah, Manohar and Banerjee, Siddhartha and Vikalo, Haris},
  booktitle={49th IEEE Conference on Decision and Control (CDC)}, 
  title={Greedy sensor selection: Leveraging submodularity}, 
  year={2010},
  volume={},
  number={},
  pages={2572-2577},
  doi={10.1109/CDC.2010.5717225}
  }

@article{JMLR:v22:20-1023,
  author  = {Jayanth Jagalur-Mohan and Youssef Marzouk},
  title   = {Batch greedy maximization of non-submodular functions: Guarantees and applications to experimental design},
  journal = {Journal of Machine Learning Research},
  year    = {2021},
  volume  = {22},
  number  = {252},
  pages   = {1--62},
  url     = {http://jmlr.org/papers/v22/20-1023.html}
}

@article{Saito2020vector,
  author  = {Saito, Yuji and Nonomura, Taku and Nankai, Koki and Yamada, Keigo and Asai, Keisuke and Sasaki, Yasuo and Tsubakino, Daisuke},
  title   = {Data-Driven Vector-Measurement-Sensor Selection Based on Greedy Algorithm},
  journal = {IEEE Sensors Letters}, volume = {4}, number = {7}, year = {2020},
  doi     = {10.1109/LSENS.2020.2999186}
}

@article{Saito2021vector,
  author  = {Saito, Yuji and Yamada, Keigo and Kanda, Naoki and Nakai, Kumi and Nagata, Takayuki and Nonomura, Taku and Asai, Keisuke},
  title   = {Data-Driven Determinant-Based Greedy Under/Oversampling Vector Sensor Placement},
  journal = {Computer Modeling in Engineering \& Sciences}, volume = {129}, number = {1}, pages = {1--30}, year = {2021},
  doi     = {10.32604/cmes.2021.016603}
}

@article{tarzanagh2018fast,
  author  = {Tarzanagh, Davoud Ataee and Michailidis, George},
  title   = {Fast Randomized Algorithms for t-Product Based Tensor Operations and
             Decompositions with Applications to Imaging Data},
  journal = {SIAM Journal on Imaging Sciences},
  volume  = {11},
  number  = {4},
  pages   = {2629--2664},
  year    = {2018},
  note    = {arXiv:1704.04362}
}

@ARTICLE{Nielsen2020-rd,
  title     = "Probing quantum processor performance with {py{GST}i}",
  author    = "Nielsen, Erik and Rudinger, Kenneth and Proctor, Timothy and
              Russo, Antonio and Young, Kevin and Blume-Kohout, Robin",
  journal   = "Quantum Sci. Technol.",
  publisher = "IOP Publishing",
  volume    =  5,
  number    =  4,
  pages     = "044002",
  month     =  jul,
  year      =  2020,
  url       = "https://iopscience.iop.org/article/10.1088/2058-9565/ab8aa4",
  copyright = "http://iopscience.iop.org/page/copyright",
  issn      = "2058-9565",
  doi       = "10.1088/2058-9565/ab8aa4"
}

@misc{CFB:2024:ttensor-DEIM,
      title={Discrete empirical interpolation in the tensor t-product framework}, 
      author={Sridhar Chellappa and Lihong Feng and Peter Benner},
      year={2024},
      eprint={2410.14519},
      archivePrefix={arXiv},
      primaryClass={math.NA},
      url={https://arxiv.org/abs/2410.14519}, 
}

@article{kernfeld2015tensor,
  title={Tensor--tensor products with invertible linear transforms},
  author={Kernfeld, E. and Kilmer, M. E. and Aeron, S.},
  journal={Linear Algebra Appl.},
  volume={485},
  pages={545--570},
  year={2015},
  publisher={Elsevier}
}

@article{hao2013facial,
  title={Facial recognition using tensor-tensor decompositions},
  author={Hao, Ning and Kilmer, Misha E and Braman, Karen and Hoover, Randy C},
  journal={SIAM Journal on Imaging Sciences},
  volume={6},
  number={1},
  pages={437--463},
  year={2013},
  publisher={SIAM}
}

@article{kilmer2008third,
  title={A third-order generalization of the matrix SVD as a product of third-order tensors},
  author={Kilmer, Misha E and Martin, Carla D and Perrone, Lisa},
  journal={Tufts University, Department of Computer Science, Tech. Rep. TR-2008-4},
  year={2008}
}

@article{strang1999discrete,
  title={The discrete cosine transform},
  author={Strang, Gilbert},
  journal={SIAM Rev.},
  volume={41},
  number={1},
  pages={135--147},
  year={1999},
  doi={10.1137/S0036144598336745}
}
\end{document}